\documentclass[12pt]{article}
\usepackage{graphicx} 
\usepackage{amsmath}
\usepackage{amsthm}
\usepackage{mathrsfs}
\usepackage{amssymb}
\usepackage{tikz} \usetikzlibrary{positioning,shapes.geometric,decorations.pathreplacing}
\usepackage[margin=1in]{geometry}
\usepackage{dsfont}
\usepackage[colorlinks=true, linkcolor=blue, citecolor=blue,
pagebackref=true]{hyperref}

\newtheorem{theorem}{Theorem}[section]
\newtheorem{lemma}[theorem]{Lemma}
\newtheorem{definition}[theorem]{Definition}
\newtheorem*{remark}{Remark}

\newtheorem{corollary}[theorem]{Corollary}

    \title{Fine statistical properties of exponential sequences modulo one}
    
\author{Mark Holland and Charlie Wilson}

\begin{document}

\maketitle

\begin{abstract}
For $\alpha>1$ and $\xi\in[0,1]$, consider the sequence $(\xi \alpha^n \mod 1)_{n\in\mathbb{N}}$. This sequence is known to be uniformly distributed modulo one for Lebesgue almost every $\xi$. In this article, we investigate the finer statistical properties of these sequences, establishing quantitative results on their hitting and recurrence behaviour. Our results include a strong Borel–Cantelli property, logarithm laws for hitting and recurrence times, and results concerning eventually-always-hitting behaviour.

\end{abstract}

\section{Introduction}\label{sec.introduction}

Consider a monotonically increasing sequence of positive real numbers $(x_n)_{n\in\mathbb{N}}$, and its sequence of fractional parts $\{ x_n\}= (x_n\mod 1)$. Typically, the sequences considered $(x_n)_{n\in\mathbb{N}}$ will be defined algebraically.
The problem of determining the distribution
of the sequence $\{ x_n\}$ has been well studied, including understanding the range of sequences that give rise to a uniform distribution. Formally, we give the following definition from \cite[Chapter 1]{Bugeaud_2012},
\begin{definition}[Uniformly distributed modulo 1]
    We say that the sequence $(x_n)_{n \in \mathbb{N}}$ is uniformly distributed modulo 1 if for any interval $[a,b] \subseteq [0,1]$ we have
    \begin{align*}
        \lim_{N\to\infty}\frac{\# \{n: 1 \leq n \leq N \text{ and } \{ x_n\} \in [a,b] \}}{N}=b-a,
    \end{align*}
    (where $\#$ denotes cardinality).
\end{definition}

For fixed $\alpha>1$, Weyl \cite{Weyl1916} showed that the sequence $\{\xi\alpha^n\}_{n \geq1 }$ is uniformly distributed modulo (1) for Lebesgue almost every $\xi\in[0,1]$. Similarly, for fixed $\xi\in[0,1]$, Koksma \cite{Koksma1935} showed that $\{\xi\alpha^n \}_{n\geq 1}$ is uniformly distributed modulo (1) for Lebesgue almost every $\alpha>1$. Further related results can be found in the early chapters of \cite{Bugeaud_2012}.

Beyond uniform distribution and the frequency of visits to a fixed set, we consider finer statistical properties of the sequence $\{\xi\alpha^n\}_{n\geq 1}$, focusing in particular on hitting-time events. For convenience, we define the maps $X_n:[0,1]\rightarrow[0,1]$ by
\[
X_n(\xi)=\{\xi\alpha^n\}.
\]

Let $A_n=[\zeta_n-r_n,\zeta_n+r_n] \subseteq [0,1]$ denote a sequence of intervals centered at $\zeta_n$ and with $r_n\to 0$. 
For each $n \geq 1$ consider the sets
$$X_n^{-1}(A_n)=\{\xi\in[0,1]: \{\xi\alpha^n\}\in A_n\},$$
and define the counting function:
\begin{equation*}
S_n(\xi)=\sum_{j=1}^{n} \mathds{1}_{A_j}(\left\{ \xi \alpha^j \right\} )=\#\{j:1\leq j \leq n: \left\{ \xi \alpha^j \right\} \in A_j\}.    
\end{equation*}
Here, $\mathds{1}_{A}$ denotes the indicator function of a set $A$. Thus, $S_n(\xi)$ counts the number of times that the sequence $({\xi\alpha^j})_{j\geq 1}$ visits the corresponding targets $A_j$ up to time $n$. The problem we address is on the almost-sure growth rate of $S_n$ for Lebesgue typical points $\xi\in[0,1]$. Clearly, if $A_n\equiv A=[a,b]$, then the uniform distribution property implies that
$$\lim_{n\to\infty}\frac{1}{n}S_n(\xi)=b-a,~\text{Lebesgue almost surely}.$$
We therefore consider the related \emph{shrinking target problem} in the case $r_n\to 0$, (so that $\mu(A_n)\to 0$). To motivate our broader approach, we state the following result. Here $\mathcal{H}^f$ denotes the Hausdorff $f-$measure, defined in section \ref{Dimension Preliminaries}.

\begin{theorem}\label{thm.BC.motivation}
Consider the sequence $\{\xi\alpha^n\}_{n \in \mathbb{N}}$ defined for
$\xi\in[0,1]$ and $\alpha>1$. 
Given $(\zeta_n)_{n \in \mathbb{N}}\in[0,1]$, let $A_n=[\zeta_n-r_n,\zeta_n+r_n] \subseteq [0,1]$, with $r_n\to 0$. We have the following cases.
\begin{enumerate}
\item[(a)] For the radii sequence $r_n$, the following dichotomy applies
\begin{itemize}
\item[(i)] if $\sum_{n \in \mathbb{N}}r_n<\infty$, then for Lebesgue almost every $\xi\in[0,1]$, there exists $C>0$ such that
\begin{equation*}
\lim_{n\to\infty}\sum_{k=1}^{n}
\mathds{1}_{A_k}(\{\xi\alpha^k\})\leq C;  
\end{equation*}
\item[(ii)] if $\sum_{n \in \mathbb{N}}r_n=\infty$,
then for Lebesgue almost every $\xi\in[0,1]$ we have
\begin{equation*}
\lim_{n\to\infty}\frac{\sum_{k=1}^{n}
\mathds{1}_{A_k}(\{\xi\alpha^k\})}{\sum_{k=1}^{n}2r_k}=1.   
\end{equation*}
Moreover, we have the following bound on the rate of convergence:
\begin{align*}
     \sum_{k=1}^n \mathds{1}_{A_k}(\{\xi\alpha^k\})
    &= \sum_{k=1}^n 2r_k+ \mathcal{O}_{\alpha,\epsilon}\left( \left(\log \left(  \sum_{k=1}^n r_k \right) \right)^{\frac{3}{2}+ \epsilon}  \left( \sum_{ k=1}^n r_k \right)^{\frac{1}{2}} \right).
\end{align*}
\end{itemize}
\item[(b)] Let $f$ be a continuous non-decreasing function with $f(r) \rightarrow0$ as $r \rightarrow 0$ and suppose that the function $r \rightarrow f(r)/r$ is monotonic. Then the following dichotomy holds.
\begin{itemize}
\item[(i)] if $\sum_{n=1}^\infty f \left( \frac{2r_n}{\alpha^n} \right)\alpha^n <\infty$, then there exists a set $E \subseteq [0,1]$ such that $\mathcal{H}^f([0,1] \backslash E)=0$ and for every $\xi\in E$, there exists $C>0$ such that
\begin{equation*}
\lim_{n\to\infty}\sum_{k=1}^{n}
\mathds{1}_{A_k}(\{\xi\alpha^k\})\leq C;  
\end{equation*}
\item[(ii)] if $\sum_{n=1}^\infty f \left( \frac{2r_n}{\alpha^n} \right)\alpha^n =\infty$, then there exists a set $F \subseteq [0,1]$ such that $\mathcal{H}^f(F)=\mathcal{H}^f([0,1])$ and for every $\xi \in F$, 
\begin{equation*}
    \lim_{n\to\infty}\sum_{k=1}^{n}
\mathds{1}_{A_k}(\{\xi\alpha^k\})=\infty . 
\end{equation*}
\end{itemize}
\end{enumerate}
\end{theorem}

By letting our dimension function be $f:x \rightarrow x^s$ for $s \in [0,1]$ and noting that $f(r)/r$ is monotone we may deduce the dimension of the set of points $\xi$ whose trajectories along the sequence $\{\xi \alpha^n\}_{n \in \mathbb{N}}$ visit a target sequence infinitely often satisfies a variational principle:
\begin{corollary}\label{hitting dimension corollary} Consider the sequence $\{\xi\alpha^n\}_{n \in \mathbb{N}}$ defined for
$\xi\in[0,1]$ and $\alpha>1$. 
Given $(\zeta_n)_{n \in \mathbb{N}}\in[0,1]$, let $A_n=[\zeta_n-r_n,\zeta_n+r_n] \subseteq [0,1]$ for all $n \in \mathbb{N}$, with $r_n\to 0$, we see
   \begin{align*}
        \dim_H \left( \left\{ \xi : \{\xi\alpha^n \} \in A_n \text{ for infinitely many } n \in \mathbb{N} \right\} \right)= \inf \left\{s \in [0,1]: \sum_{n \in \mathbb{N}}r_n^s \alpha^{n(1-s)}<\infty\right\}.
   \end{align*}
\end{corollary}

We remark that Theorem \ref{thm.BC.motivation} gives quantitative asymptotics on the frequency of visits of $\left\{ \xi\alpha^n \right\}_{n \in \mathbb{N}}$ to the shrinking target sequence $(A_n)_{n \in \mathbb{N}}$, and these estimates are relative to the partial sums
$\sum_{k=1}^{n}\mu(A_n)$. The focus of this article is on exponential sequences. Our techniques for handling exponential sequences do extend to other sequences, but with results limited to super-polynomial stretched-exponential type. More general sequences are discussed in section \ref{sec.general}.

The dichotomy result obtained in Theorem \ref{thm.BC.motivation} align with the conclusions associated to the First and Second Borel-Cantelli Lemmas. For completeness, we recall the Borel-Cantelli Lemmas (BC1), and respectively (BC2) as follows.  Let $(\Omega, \mathcal{A}, \mu)$ be a measure space, where $\mathcal{A}$ is a $\sigma$-algebra on $\Omega$ and $\mu$ a measure. Letting $(B_i)_{i \in \mathbb{N}}$ be a sequence of sets in $\mathcal{A}$,
$\limsup B_i$ is defined by:
$$\limsup_{i\rightarrow \infty} B_i=\bigcap_{n=1}^{\infty}\bigcup_{k=n}^{\infty}B_k,$$
and consists of elements in $\Omega$ which belong to infinitely many of the $B_i$. The first Borel-Cantelli lemma is stated as follows.
\begin{lemma}[BC1] \label{convergence_bc}
    Let $(\Omega, \mathcal{A}, \mu)$ be a measure space. Suppose that $(B_i)_{i \in \mathbb{N}}$ is a sequence of sets in $\mathcal{A}$. If $\sum_{i=1}^n \mu(B_i) < \infty$ then $\mu(\limsup B_i)=0$.
\end{lemma}
We note that item (i) in Theorem \ref{thm.BC.motivation}
is consistent with (BC1) where we consider the sequence $X_n^{-1}(A_n)$ in place of $B_n$ in the statement of the Lemma. As part of the proof of the Theorem, we show that summability of $\mu(X_n^{-1}(A_n))$ is equivalent to having summability of $r_n$.

For the Second Borel-Cantelli Lemma, there are several variants. The basic version applies to the case where $(\Omega, \mathcal{A}, \mu)$ is a probability measure space, and the sets in
$(B_i)_{i \in \mathbb{N}}$ are pairwise independent. This is the following result:
\begin{lemma}[BC2] \label{divergence1_bc}
    Let $(\Omega, \mathcal{A}, \mu)$ be a probability measure space. Suppose that $(B_i)_{i \in \mathbb{N}}$ is a sequence of pairwise independent sets in $\mathcal{A}$, i.e. $\mu(B_i \cap B_j)=\mu(B_i)\mu(B_j)$ for all $i,j \in \mathbb{N}$ with $i \neq j$. If $\sum_{i=1}^n \mu(B_i) = \infty$ then $\mu(\limsup B_i)=1$.
\end{lemma}
For elements $\omega\in\limsup A_i$, the conclusion of (BC2)
does not provide information on the distribution of $i\in\mathbb{N}$ for which $\omega\in A_i$. Indeed, this distribution could be quite sparse in $\mathbb{N}$. For example, consider the interval $[0,1]$, and the sequence of sets $(A_i)_{i \in \mathbb{N}} \subseteq [0,1]$  constructed inductively as follows in stages, for $K\in \mathbb{N}$, starting at 1.

At stage $K$, we partition $[0,1]$ into $2^K$ dyadic intervals:
\[
I_{K,j}=\left[\frac{j}{2^K},\frac{j+1}{2^K}\right],
\qquad j \in \{0,\ldots,2^K-1\} .
\]
Having defined the $A_i$ at stage $K-1$, we let the subsequent $2^{2K}$ not yet defined $A_i$-sets all be $I_{k,0}$. Then, we list the $2^K$ dyadic intervals ($I_{K,j}$) and the subsequent $2^K$ $A_i$-sets will be each of these, so that each interval appears exactly once as one of the $A_i$. This completes stage $K$ of the construction.
These targets shrink in measure to $0$ and it is clear that excluding the point $0$ all points lie in the targets infinitely often but at a sparse rate.

This motivates the definition of the \emph{strong Borel-Cantelli} (SBC) property which we state as follows:
\begin{definition}\label{def.SBC}
Let  $(\Omega, \mathcal{A}, \mu)$ be a measure space and suppose that $(E_i)_{i \in \mathbb{N}}$ is a sequence of sets in $\mathcal{A}$. We say that the Strong Borel-Cantelli (SBC) property holds for $(E_i)_{i \in \mathbb{N}}$ if for $\mu$ almost every $\omega\in\Omega$ we have
\begin{equation*}
    \lim_{n\to\infty}\frac{\sum_{k=1}^{n}
\mathds{1}_{E_k}(\omega)}{\sum_{k=1}^{n}\mu(E_k)}=1.
\end{equation*}
We assume necessarily that $\sum_{k=1}^{n}\mu(E_k)\to\infty$
as $n\to\infty$.
\end{definition}
Clearly, item (ii) of Theorem \ref{thm.BC.motivation}
is consistent with having the (SBC) property, where we take
$E_n$ in Definition \ref{def.SBC} to match
the sets $X_n^{-1}(A_n)=\{\xi\in[0,1]:\{\xi\alpha^n\}\in A_n\}$, where
$A_n=[\zeta_n-r_n,\zeta_n+r_n]$. An important remark is that the sets $X_n^{-1}(A_n)$ are not independent, thus (BC2) cannot be directly applied to deduce even the weaker version of (ii), to determine the measure of $\xi\in[0,1]$ for which 
$\sum_{k=1}^{n}
\mathds{1}_{A_k}(\{\xi \alpha^k \}) \to \infty$ (as $n\to\infty$).
As part of the proof of the Theorem, we similarly show that 
$\mu(X_n^{-1}(A_n))$ is asymptotic to that of $2r_n$ and that instead of independence we have something closer to a mixing condition hold: $\mu(X_n^{-1}(A_n) \cap X_m^{-1}(A_m))-\mu(X_n^{-1}(A_n))\mu(X_m^{-1}(A_m)) $ shrinks as $n,m$ diverge from one another.

The paper is structured as follows. In the remainder of Section~\ref{sec.introduction} we discuss the motivation for studying the problem, stemming from number theory, and mention some prominent known results. We also go on to state the motivation for the proof techniques arising from developments in dynamics and ergodic theory. Despite the fact that the sequence $X_n(\xi)$ is not strictly dynamical in nature, it does have properties akin to mixing and measure preserving systems. Later within this Section, we state results related to hitting time statistics, return time statistics, and eventually always hitting statistics. In Section \ref{notation and prelims} we state relevant definitions and preliminary results necessary to establish our results. In Section \ref{statements of proofs of auxiliary lemmas} we state and prove auxiliary lemmas associated to the establishing strong Borel-Cantelli property, and quantitative results for hitting frequencies. 
Section \ref{prelim lemmas for hitting} establishes results on the asymptotics of mixing, and asymptotic estimates on closeness to measure preserving for the events under consideration.
Section \ref{Main proof section} proves Theorem \ref{thm.BC.motivation} using Lemma \ref{SBC lemma} and Lemmas \ref{Bn measure lemma}-\ref{near independence general case}.
Section \ref{section EAH} proves Theorem \ref{thm.eah}, (eventually always hitting). Section \ref{hitting time section} proves the logarithm law Theorem \ref{thm.hitting}, establishing the time it takes for a typical point to hit a small interval.  
Section \ref{return time section} addresses the recurrence problem, mirroring the structure of Section $\ref{prelim lemmas for hitting}$, and contains the proof of Theorem \ref{thm.recurrence.motivation}. The paper concludes in Section \ref{sec.general} with a discussion of more general sequences beyond the exponential type.

\subsection{Motivation from number theory}
The sequence $\{\xi \alpha^n\}_{n \in \mathbb{N}}$ arises naturally in the study of uniform
distribution modulo one, and its metric properties have attracted sustained interest since the
foundational work of Weyl and Koksma.
In 1916, Weyl \cite{Weyl1916} established that
for all $\alpha>1$ and Lebesgue almost every $\xi$
the sequence $\{\xi \alpha^n\}$ $(n \in \mathbb{N})$ is uniformly distributed over the unit interval. In duality,
in 1935, Koksma \cite{Koksma1935} established that for
$\xi\neq 0$, and for all $\alpha>1$ outside a set of Lebesgue measure zero, the sequence $\{\xi \alpha^n\}$ $(n \in \mathbb{N})$ is uniformly distributed across the unit interval. For further details of these and other results in the area, see 
\cite[Chapter 1]{Bugeaud_2012}.

We see that these statements hold for almost every set of pairs $\xi$ and $\alpha$. However, the exceptional set of pairs $(\xi,\alpha)$ is non-empty. For example, in the case $\xi=1$ and $\alpha=2+\sqrt{2}$, the sequence $\{\xi \alpha^n \}_{n \in \mathbb{N}}$ limits to $1$ and so does not distribute uniformly.
Thus, despite having a uniform distribution for Lebesgue almost every pair $(\xi,\alpha)$, we are able to find pairs with anomalous behaviour. For example, for $\xi=1$, we can find uncountably many $\alpha>1$ such that $\{\alpha^n \}$ lies in $[0,0.5]$ for all $n$, as evidenced by the work of Vijayaraghavan \cite{Vija}. He established that
    for every sequence $(r_n)_{n\geq1}$ of real numbers and for every positive real number $\epsilon$, there exist uncountably many real numbers $\alpha>1$ such that $||\alpha^n - r_n|| \leq \epsilon $ for every positive integer $n$. Throughout $||x||$ denotes the distance between $x$ and its nearest integer).
This result was improved by Pollington \cite{pollington} who established that the set of such $\alpha$ with this property is of full Hausdorff dimension. 

Much of the study in this area has been dedicated to the study of exceptional sets, that is, pairs $(\xi, \alpha)$ that do not conform to the uniform distribution properties established by Weyl and Koksma's results. There is a specific interest in pairs $(\xi,\alpha)$ such that $\{\xi \alpha^n\}_{n \in \mathbb{N}}$ limits to fixed values. In the case where $\alpha$ is algebraic, such pairs can be completely classified; see \cite[Chapter 3]{Bugeaud_2012}, which also contains discussions and results for more general $\alpha$.

With continued interest in this problem, we seek to state quantitative expressions about limiting properties of the sequence $\{ \xi \alpha^n\}$. Specifically, our motivation is to study the nature of the frequency with which typical points hit a shrinking target. 
When we allow our intervals to shrink in size, the shrinking target property holds. Specifically, for fixed $\alpha>1$ and typical $\xi$, the number of terms in the sequence lying in their corresponding intervals will tend to the sum of the measure of the target intervals. This provides a leap forward from classical results of Weyl and Koksma on the uniform distribution of these sequences, moving from a statement about where the sequence distributes across the whole interval uniformly to quantitative statements about small scale distribution. We go further and also quantify the dimension of the set of $\xi$ which does not possess this property.

\subsection{Motivation from hitting time statistics for dynamical systems.}
Results on Strong Borel-Cantelli properties, analogous to those obtained in Theorem~\ref{thm.BC.motivation}, have been obtained for a wide class dynamical systems, see \cite{Gupta_2010}, \cite{Galatolokim}, \cite{ganotaki2021eventuallyhittingpoints}, \cite{DongKimBC}, \cite{Holland2015AlmostSC}, \cite{Kirsereturningpoints}, \cite{KirsebomKundePersson}, and \cite{persson2024strongborelcantellilemmarecurrence}.
In these cases, the setup is a dynamical system 
$f:\mathcal{X}\to\mathcal{X}$, with $f$
preserving an ergodic measure $\mu$. For a sequence of measurable sets $(B_n)_{n\geq 0}$ and $x\in\mathcal{X}$, the counting function
$$S_n(x)=\sum_{j=1}^{n}\mathds{1}_{B_n}(f^n x)$$
is studied, under the assumptions that 
$\sum_{n \in \mathbb{N}}\mu(B)=\infty$.
Under assumptions on the structure of the sets $(B_n)$, and the ergodic properties of $f:\mathcal{X}\to\mathcal{X}$ it is shown that $S_n(x)\to\infty$ for $\mu$-almost every $x\in\mathcal{X}$,
and the rate at which $S_n(x)\to\infty$ depends on the speed at which $\mu(B_n)\to 0$ (thereby obtaining an SBC property). To establish SBC, assumptions about mixing, smoothness of the measure $\mu$, and geometry of the target sets are required.

For the sequence $X_n(\xi)=\{\xi\alpha^n\}$, a dynamical approach cannot be used in general.
Indeed, suppose that $X_n(\xi)=\phi(f^n(\xi))$, with
$f:\mathcal{X}\to\mathcal{X}$ a transformation preserving the measure, and $\phi:\mathcal{X}\to\mathbb{R}$ a measurable function. By considering $X_1(\xi)$, this suggests taking the map $f(\xi)=\{\xi\alpha\}$ with
$\phi(\xi)=\xi$. However, when $\alpha\not\in\mathbb{N}$ it follows that for general $\xi\in X$ that we have 
$$f^2(\xi)=\{\alpha\{\alpha \xi\}\}\neq
\{\alpha^2\xi\}=X_2(\xi).$$

There are special sequences for which $X_n(\xi)$ can be represented via a dynamical system, and this includes the case $\alpha\in\mathbb{N}$, where $f(\xi)=\alpha \xi \mod 1$. For polynomial growing sequences of the form $X_n(\xi)=\{\xi n\}$, then $X_n(\xi)$ is represented by the rotation map applied to the origin, namely $f^n(0)$, with $f(x)=x+\xi\mod 1$.

Thus, the methods used to prove SBC for dynamical systems do not readily apply in our case, except
for exceptional cases, such as $\alpha\in\mathbb{N}$. However, our approach is to make use of the rapid growth of the sequence to obtain bounds on the mixing rates, in particular to bound
$$|\mu\{(X_n\in A) \cap (X_m \in B)\}-\mu\{X_n\in A\}\mu\{X_m\in B\}| $$
as $n, m$ and $|n-m|\to\infty$. The corresponding sets $A, B$ will be the relevant shrinking target sets. 
This allows us to recover the probabilistic limit laws (such as SBC) as
established for dynamical systems.

\subsection{Eventually always hitting time statistics}\label{EAH section}

For $\zeta\in[0,1]$, consider the (nested)
sequence of intervals
$A_n=[\zeta-r_n,\zeta+r_n]$ centered at $\zeta$, and 
the sets
$$E_{k,n}=\{\xi\in[0,1]: \{\xi\alpha^k\}\in A_n\}.$$
The \emph{eventually always hitting} (EAH) event $\mathcal{E}_{ah}$
is given by
\begin{equation}
\mathcal{E}_{ah}=\bigcup_{n=1}^{\infty}\bigcap_{m=n}^{\infty}
\bigcup_{k=1}^{m}E_{k,m}.    
\end{equation}
Equivalently, $\xi\in\mathcal{E}_{ah}$ if, for the sequence $(A_n)$,
there exists $n_0(\xi)$ such that for all $n\geq n_0$, we have
$$\{X_1(\xi),\ldots,X_{n}(\xi)\}\cap A_{n}\neq\emptyset.$$
Given the specific structure of $(A_n)$, the set $\mathcal{E}_{ah}$
is also the set of points for the which there exists $n_0$ such
that for all $n\geq n_0$, we have
$$\min_{1\leq k\leq n}d(X_n(\xi),\zeta)\leq r_n.$$ 
The set $\mathcal{E}_{ah}$ has been studied extensively for dynamical systems; see \cite{ganotaki2021eventuallyhittingpoints}, where attention has focused on the properties of the target sets that lead to 
$\mu(\mathcal{E}_{ah})$ taking values zero or one. In our situation, we state the following result.
\begin{theorem}\label{thm.eah}
Consider the sequence $\{\xi\alpha^n\}_{n \in \mathbb{N}}$ defined for
$\xi\in[0,1]$ and $\alpha>1$. 
Given $\zeta\in[0,1]$, let $A_n=[\zeta-r_n,\zeta+r_n] \subseteq [0,1]$. 
For $\epsilon>0$, and $n\geq 1$ consider the sequence $r_n>\frac{(\log n)^{2+\epsilon}}{n}$ with $r_n\to 0$.
Then 
$$\mu(\mathcal{E}_{ah}(A_n))=1.$$ 
\end{theorem}
We state the following corollary.
\begin{corollary}\label{cor.eah}
Consider the sequence $\{\xi\alpha^n\}_{n \in \mathbb{N}}$ defined for
$\xi\in[0,1]$ and $\alpha>1$. 
Consider monotone sequences $u_n$ and $v_n$
satisfying $\sum_{n \in \mathbb{N}} u_n<\infty$, and for any $\epsilon>0$, $v_n>(\log n)^{2+\epsilon}/n$. Then for Lebesgue almost every $\zeta$
we have
\begin{equation*}
\mu\{ u_n<\min_{k\leq n-1}d(X_{n}(\xi),\zeta)<v_n\;
\text{ eventually } \}=1.   
\end{equation*}
\end{corollary}

Theorem \ref{thm.eah} and Corollary \ref{cor.eah} are proved in Section \ref{section EAH}.

\subsection{Logarithm laws for hitting times}
As we have established SBC and EAH results for hitting, motivated by techniques from ergodic theory, we are able to make statements about the amount of time before a typical trajectory hits a prescribed target.

Consider the sequence $X_n(\xi)=\{\xi\alpha^n\}$,
and let $A\subset[0,1]$ be a Lebesgue measurable set.
   We define the hitting time for a set $A$ to be:
   \begin{align*}
       \tau_A(\xi):= \min \{ k \in \mathbb{N}:\,X_k(\xi) \in A\}.
   \end{align*}

\begin{theorem}\label{thm.hitting}
 Let $B(\zeta,r) \subseteq[0,1]$ denote a ball centered at $\zeta \in [0,1]$ and of radius $r>0$. Then we have for Lebesgue almost every $\xi$:
    \begin{align*} 
        \lim_{r \rightarrow 0} \frac{\log( \tau_{B(\zeta,r)}(\xi))}{-\log(\mu(B(\zeta,r)))} =1.
    \end{align*}
\end{theorem}
The proof of Theorem \ref{thm.hitting} is given in Section \ref{hitting time section}

\subsection{Recurrence statistics}
Instead of considering the hitting target properties for the sequence $\left\{\xi \alpha^n\right\}$ where the targets are centred around predetermined points, as in Theorem \ref{thm.BC.motivation}, it is equally natural to consider the recurrence problem where the targets are fixed around the starting point $\xi$. 
That is to say instead of considering for some fixed sets $A_n$ the sets:
\begin{align*}
    \{\xi: X_n(\xi) \in A_n\}.
\end{align*}

We consider, for a sequence of radii $(r_n)_{n \in \mathbb{N}}$ the set of points which return after $n$ steps to within $r_n$ of themselves. Specifically we consider
\begin{align*}
    \{\xi: X_n(\xi) \in B(\xi,r_n)\}.
\end{align*}
More generally, shrinking target problems concern how an orbit encounters a sequence of externally prescribed sets, whereas recurrence concerns the special case in which the targets are determined by the initial point of the orbit itself.


\begin{theorem}\label{thm.recurrence.motivation}
Consider the sequence $\{\xi\alpha^n\}_{n \in \mathbb{N}}$ defined for
$\xi\in[0,1]$ and $\alpha>1$, and suppose $(r_n)_{n \in \mathbb{N}}$ is a sequence with $r_n\to 0$.
\begin{enumerate}
\item[(a)] For the radii sequence $r_n$, the following dichotomy applies
\begin{itemize}
\item[(i)] Suppose $\sum_{n\in \mathbb{N}}r_n<\infty$. Then for Lebesgue almost every $\xi\in[0,1]$, there exists $C>0$ such that for all $n\geq 1$ 
\begin{equation*}
\sum_{k=1}^{n}
\mathds{1}_{B(\xi,r_k)}(\{\xi\alpha^k\})<C;    
\end{equation*}
\item[(ii)] Suppose $\sum_{n \in \mathbb{N}}r_n=\infty$.
Then for Lebesgue almost every $\xi\in[0,1]$ we have
\begin{equation*}
\lim_{n\to\infty}\frac{\sum_{k=1}^{n}
\mathds{1}_{B(\xi,r_k)}(\{\xi\alpha^k\})}{\sum_{k=1}^{n}2r_k}=1.    
\end{equation*}
Moreover, we have the following bound on the rate of convergence:
\begin{align*}
     \sum_{k=1}^n \mathbf{}{1}_{B(\xi,r_k)}(\{\xi\alpha^k\})
    &= \sum_{k=1}^n 2r_k+ \mathcal{O}_{\alpha,\epsilon}\left( \left(\log \left(  \sum_{k=1}^n r_k \right) \right)^{\frac{3}{2}+ \epsilon}  \left( \sum_{ k=1}^n r_k \right)^{\frac{1}{2}} \right).
\end{align*}
\end{itemize}
\item[(b)]
Let $f$ be a continuous non-decreasing function such that $f(r) \rightarrow0$ as $r \rightarrow 0$ and $f(r)/r$ is monotonic. Then we have the following dichotomy:
\begin{itemize}
\item[(i)] if $\sum_{n\in \mathbb{N}}f \left( \frac{2r_n}{\alpha^n} \right)\alpha^n <\infty$, then there exists a set $E \subseteq [0,1]$ such that $\mathcal{H}^f([0,1] \backslash E)=0$ and for every $\xi\in E$, there exists $C>0$ such that
\begin{equation*}
\lim_{n\to\infty}\sum_{k=1}^{n}
\mathds{1}_{B(\xi,r_k)}(\{\xi\alpha^k\})\leq C;  
\end{equation*}
\item[(ii)] if $\sum_{n \in \mathbb{N}} f \left( \frac{2r_n}{\alpha^n} \right)\alpha^n =\infty$, then there exists a set $F \subseteq [0,1]$ such that $\mathcal{H}^f(F)=\mathcal{H}^f([0,1])$ and for every $\xi \in F$, 
\begin{equation*}
    \lim_{n\to\infty}\sum_{k=1}^{n}
\mathds{1}_{B(\xi,r_k)}(\{\xi\alpha^k\})=\infty.  
\end{equation*}
\end{itemize}
\end{enumerate}
\end{theorem}

We have the analogous corollary:

\begin{corollary}\label{return dimension corollary} Consider the sequence $\{\xi\alpha^n\}_{n \in \mathbb{N}}$ defined for
$\xi\in[0,1]$ and $\alpha>1$. Suppose $(r_n)_{n \in \mathbb{N}}$ is a sequence with $r_n\to 0$.
   \begin{align*}
        \dim_H \left( \left\{ \xi : \{\xi\alpha^n \} \in B(\xi,r_n) \text{ for infinitely many } n \in \mathbb{N} \right\} \right)= \inf \left\{s \in [0,1]: \sum_{n \in \mathbb{N}}r_n^s \alpha^{n(1-s)}<\infty\right\}.
   \end{align*}
\end{corollary}

The proof of Theorem \ref{thm.recurrence.motivation} and Corollary \ref{return dimension corollary} is given in Section \ref{sec.proof.recurrence}.

\section{Notation and preliminary lemmas}\label{notation and prelims}
 We state here notation and existing technical results that will be used in the proofs of the previously stated theorems.

 It should be clear from context, but $\mu$ shall denote the Lebesgue measure on $[0,1]$, unless used in Lemmas from the literature for which it may denote a more general measure. We reiterate that throughout, for $n \geq 1$,
 $$X_n(\xi)= \{\xi \alpha^n\}$$ denotes the process we are considering.
 \subsection{Standard lemmas used for hitting target results}


The following result is a key lemma at the heart of the proof of Lemma \ref{SBC lemma}. It is a standard tool for turning statements about the rate of measure preserving of a mixing dynamical system into quantitative statements about hitting. This result and proof can be found in \cite[Lemma $1.5$]{10.1093/oso/9780198500834.001.0001}.

\begin{lemma}\label{Persson lemma}
    Let $X$ be a measure space with measure $\mu$ such that $0<\mu(X)< \infty$. Let $(f_k(x))_{k \in \mathbb{N}}$ be a sequence of non-negative $\mu$-measurable functions, and let $(\phi_k)_{k \in \mathbb{N}}$ and $(f_k)_{k \in \mathbb{N}}$ be a sequence of numbers such that 
    \[0 \leq f_k \leq \phi_k \text{ for } k \in \mathbb{N}.\]
    Write
        \begin{align*}
        \Phi(n)= \sum_{k=1}^{n} \phi_k ~,
    \end{align*}
    and suppose that $\Phi(N) \rightarrow \infty$ as $N \rightarrow \infty$. Suppose that for arbitrary integers $m,n~ (1 \leq m < n)$ we have
    \begin{align}
        \int_X \left( \sum_{m \leq k \leq n} \left( f_k - \int_X f_k d\mu \right) \right)^2 d\mu \leq K \sum_{m \leq k < n} \phi_k ~
    \end{align}
    for an absolute constant $K$. Then for any $\epsilon >0$, and for almost all $x$, we have, as $N \rightarrow \infty$,
    \begin{align*}
        \sum_{m < k \leq n} f_k(x) = \sum_{m < k \leq n} \int_X f_k d\mu + \mathcal{O} \left( (\log \Phi(n+1))^{\frac{3}{2}+ \epsilon}  \Phi(n+1)^{\frac{1}{2}} \right) .
    \end{align*}

\end{lemma}

\subsection{Dimension preliminaries}\label{Dimension Preliminaries}
We state here the definitions of the Hausdorff measure and, subsequently, the Hausdorff dimension. For further details and the wider context of dimension theory, see \cite{Falconer}. Let $r(B)$ denote the radius of the ball $B$ and $d(S)$ denote the diameter of the set $S$, that is:
\begin{align*}
    d(S):= \sup_{x,y \in S} |x-y| .
\end{align*}

To introduce the notion of dimension, we first need to introduce the definition of a dimension function. A function $f : [0,\infty) \to [0,\infty)$ is called a \emph{dimension function} if it is continuous, non-decreasing, and satisfies $f(r) \to 0$ as $r \to 0$.

For a $F \subset \mathbb{R}^d$ for some $d \in \mathbb{N}$ and any $0<\delta\leq \infty$. A countable collection of sets $(B_i)_{i \in \mathbb{N}} \in \mathbb{R}^d$ such that $F \subseteq \bigcup_{i \in \mathbb{N}} B_i$ and $d(B_i) \leq \delta$ for all $i$, is called a \emph{$\delta$-cover} of $F$. For any $f$ a dimension function, let
\begin{align*}
    \mathcal{H}^f_{\delta}(F) := \inf \left\{ \sum_{i \in \mathbb{N}} f\left(d(B_i)\right): \{ B_i\} \text{ is a } \delta \text{-cover of } F \right\}.
\end{align*}
We define the \textit{$f$-dimensional Hausdorff measure of F} (otherwise called the Hau
sdorff $f$-measure) to be the following limit
\begin{align*}
   \mathcal{H}^f(F) = \lim_{\delta \rightarrow \infty } \mathcal{H}^f_{\delta}(F).
\end{align*}
It is common to consider the dimension function $f:x \rightarrow x^s$ for $s$ some positive real~$s$. In this case, we simply denote $H^f$ as $H^s$. With this choice of dimension function, the \textit{Hausdorff dimension of F} is defined as
\begin{align*}
    \dim^s_H(F) := \inf \left\{ s \geq 0 : \mathcal{H}^s(F)=0  \right\}.
\end{align*}
For a sequence of sets we have the following two results to provide boundings on the Hausdorff $f$ dimensions and measures of the limsup of the sequence of sets. The first is colloquially known as the Hausdorff-Cantelli Lemma stated as Lemma $3.10$ in \cite{Bernik_Dodson_1999}. The original statement was initially stated only for the case where the dimension function chosen was $f: x\rightarrow x^s$, but we state the more general case here.
\begin{lemma}[Hausdorff-Cantelli lemma]\label{hausdorfcantellilemma}
    Let $(E_i)_{i \in \mathbb{N}}$ be a sequence of Lebesgue measurable subsets such that $d(E_i) \rightarrow 0$ as $i \rightarrow \infty$. Suppose that for a dimension function $f$ we have
    \begin{align}\label{convergencestatement HC}
        \sum_{i=1}^\infty f(d(E_i)) <\infty.
    \end{align}
Then,
\begin{align*}
    \mathcal{H}^f \left(\limsup_{i \rightarrow\infty } E_i \right)=0.
\end{align*}
\end{lemma}

The proof of this is fairly standard, and we postpone it until the appendix.

This provides a useful tool to show that the $f-$dimensional Hausdorff measure is 0, the following lemma provides a technique to show that it is positive. This is called the Mass Transference Principle, developed by Beresnevich and Velani in \cite{Masstransference}.

\begin{theorem}[Mass Transference Principle, Beresnevich--Velani]\label{OG mass transferrence}
Let $\{B_i = B(x_i, r_i)\}_{i \in \mathbb{N}}$ be a sequence of balls in $\mathbb{R}^k$ with $r_i \to 0$ as $i \to \infty$. Let $f$ be a dimension function such that $r^{-k} f(r)$ is monotonic.

Suppose that for any ball $B \subset \mathbb{R}^k$,
\[
\mathcal{H}^k\left( B \cap \limsup_{i \to \infty} B_i^f \right) = \mathcal{H}^k(B),
\]
where $B_i^f := B\big(x_i, f(r_i)^{1/k} \big)$ and $\mathcal{H}^k$ denotes $k$-dimensional Lebesgue measure.

Then, for any ball $B \subset \mathbb{R}^k$,
\[
\mathcal{H}^f\left( B \cap \limsup_{i \to \infty} B_i \right) = \mathcal{H}^f(B),
\]
where $\mathcal{H}^f$ is the Hausdorff measure associated with the dimension function $f$.
\end{theorem}

\section{Statement and proofs of auxiliary lemmas}\label{statements of proofs of auxiliary lemmas}

\subsection{Strong Borel-Cantelli lemma}
This section is dedicated to technical Lemmas developed for the purpose of this paper that will be at the heart of the proofs of the statements made in the first chapter. Many of these results are found by adapting techniques from existing work in ergodic theory to our case which cannot be represented as a dynamical system. 
\begin{lemma}\label{SBC lemma}
      Let $(\Omega, \mathcal{A},\mu)$ be a measure space and let $(H_n)_{n \in \mathbb{N}}$ be a sequence of $\mu$-measurable sets. Let $(\Psi_n)_{n \in \mathbb{N}}$ be a sequence of real numbers taking values in $[0,1]$ and assume $\sum_{n=1}^{\infty}\Psi_n =\infty$. Suppose that there exist $c \in \mathbb{R}$ and $\alpha>1$ such that;
    \begin{align}
        |\mu(H_n)-\Psi_n| &\leq \frac{c \Psi_n}{\alpha^n} ~ \text{for all } n \in \mathbb{N}, \label{limit close hit} \\
        |\mu(H_n \cap H_m)-\mu(H_n)\mu(H_m)| &\leq \frac{c \Psi_n}{\alpha^{n-m}} ~ \text{for all } m,n \in \mathbb{N} \text{ with } m<n. \label{intersection H hit}
    \end{align}
then we have for almost every $\xi \in \Omega $:
    \begin{align}\label{limitHk}
    \lim_{n \rightarrow \infty} \frac{\sum_{k=1}^n \mathds{1}_{H_k}(\xi)}{\sum_{k=1}^n \mu(H_k)}=\lim_{n \rightarrow \infty} \frac{\sum_{k=1}^n \mathds{1}_{H_k}(\xi)}{\sum_{k=1}^n \Psi_k} =1 ~.
\end{align}
Moreover, we have the following asymptotic bound for almost every $\xi$:
\begin{align}\label{SBC with error}
    \sum_{k=1}^n \mathds{1}_{H_k}(\xi)
    &= \sum_{k=1}^n \mu(H_k)+ \mathcal{O}\left( \left(\log \left(  \sum_{1 \leq k \leq n} \Psi_k \right) \right)^{\frac{3}{2}+ \epsilon}  \left( \sum_{1 \leq k \leq n} \Psi_k \right)^{\frac{1}{2}} \right).
\end{align}
\end{lemma}

\begin{proof}[Proof of Lemma \ref{SBC lemma}]

We first let $\sum_{k=1}^\infty \frac{1}{\alpha^k}=A$ and go about showing the first equality of (\ref{limitHk}). We note that:
\begin{align*}
  \frac{\sum_{k=1}^n \mathds{1}_{H_k}(\xi)}{\sum_{k=1}^n \Psi_k}&= 
  \frac{\sum_{k=1}^n \mathds{1}_{H_k}(\xi)}{\sum_{k=1}^n \mu(H_k)}
  \times \frac{\sum_{k=1}^n \mu(H_k)}{\sum_{k=1}^n \Psi_k} .
\end{align*}
Upon taking limits it suffices to show that the latter term ($\sum \mu(H_k)/\sum \Psi_k$) tends to one. We show this as follows:
\begin{align*}
   \left| \frac{\sum_{k=1}^n \mu(H_k)}{\sum_{k=1}^n \Psi_k} -1 \right| &= \left| \frac{\sum_{k=1}^n \mu(H_k)- \sum_{k=1}^n\Psi_k}{\sum_{k=1}^n \Psi_k} \right| \\
   \leq \frac{ \sum_{k=1}^n \left| \mu(H_k)-\Psi_k  \right|}{\sum_{k=1}^n \Psi_k} &\leq  \frac{ \sum_{k=1}^n c\frac{\Psi_k}{\alpha^k}}{\sum_{k=1}^n \Psi_k}\leq \frac{c \sum_{k=1}^n \frac{1}{\alpha^k}}{\sum_{k=1}^n \Psi_k} \leq \frac{cA}{\sum_{k=1}^n \Psi_k} .
\end{align*}
The result follows from taking limits of this:
\begin{align*}
    \lim_{n \rightarrow \infty} \left| \frac{\sum_{k=1}^n \mu(H_k)}{\sum_{k=1}^n \Psi_k} -1 \right| \leq \lim_{n \rightarrow\infty} \frac{cA}{\sum_{k=1}^n \Psi_k} =0 .
\end{align*}

  We now employ Lemma \ref{Persson lemma} and write $f_k=\mathds{1}_{H_k}(\xi)$. We therefore bound the following:
\begin{align}
        \int \left( \sum_{m \leq k \leq n} \left( f_k - \int f_k d\mu \right) \right)^2 d\mu  &=    \int \left( \sum_{m \leq k \leq n} \left( \mathds{1}_{H_k}(\xi) - \int\mathds{1}_{H_k}(\xi) d\mu \right) \right)^2 d\mu \nonumber \\
        &=  \int \left( \sum_{m \leq k \leq n} \left( \mathds{1}_{H_k}(\xi) - \mu(H_k) \right) \right)^2 d\mu. ~ \label{the bounding integral}
\end{align}
For each $m\leq k\leq n$ we have
\begin{align*}
    \int \left( \mathds{1}_{H_k}(\xi) - \int \mathds{1}_{H_k}(\xi) d\mu \right)^2 d\mu &= \mu(H_k)-\mu(H_k)^2, \\
    \int \left( \mathds{1}_{H_s}(\xi) - \int \mathds{1}_{H_s}(\xi) d\mu \right)\left( \mathds{1}_{H_t}(\xi) - \int \mathds{1}_{H_t}(\xi) d\mu \right) d\mu &= \mu(H_s \cap H_t) - \mu(H_s)\mu(H_t),
\end{align*}
    and hence
\begin{multline}\label{eq_bc_lemma_split1}
        \int \left( \sum_{m < k \leq n} \left( f_k - \int f_k d\mu \right) \right)^2 d\mu \\
     = 2\sum_{m \leq s <t \leq n} (\mu(H_s \cap H_t) - \mu(H_s)\mu(H_t)) + \sum_{m \leq k \leq n} (\mu(H_k)-\mu(H_k)^2).
     \end{multline}
 The right hand side of equation \eqref{eq_bc_lemma_split1} can be bounded as follows   
     \begin{align*}
    &\leq \sum_{m \leq s <t \leq n} \frac{c\Psi_t}{\alpha^{t-s}} +\sum_{m \leq k \leq n} \mu(H_k) \\
    &\leq \sum_{m <t \leq n} c\Psi_t \sum_{s=m}^{t-1} \frac{1}{\alpha^{t-s}} +\sum_{m \leq k \leq n} \Psi_k(1+c\alpha^{-k}) \\
    &=(1+c+cA) \sum_{m \leq k \leq n} \Psi_k,
\end{align*}
where in the last line we have used that
$\sum_{s=m}^{t-1} \frac{1}{\alpha^{t-s}}\leq A$.

Then we apply Lemma \ref{Persson lemma} with $\Phi(n)=  \sum_{k=1}^n (1+c+cA) \Psi_k$. For any $\epsilon>0$ we have:
\begin{align*}
    \sum_{k=1}^n f_k = \sum_{k=1}^n \mathds{1}_{H_k}(\xi) &= \sum_{k=1}^n \mu(H_k)+ \mathcal{O} \left( (\log \Phi(n))^{\frac{3}{2}+ \epsilon}  \Phi(n)^{\frac{1}{2}} \right) \\
    &= \sum_{k=1}^n \mu(H_k)+ \mathcal{O} \left( \left(\log \left( c \sum_{1 \leq k \leq n} \Psi(k) \right) \right)^{\frac{3}{2}+ \epsilon}  \left(c \sum_{1 \leq k \leq n} \Psi(k) \right)^{\frac{1}{2}} \right).
\end{align*}
\end{proof}

\subsection{Quantitative results on hitting frequencies}
For $\xi\in\limsup B_k$, the sequence $n_k$ such that
$\xi\in B_{n_k}$ can in general by sparse. The following result quantifies the frequency of last visit relative to a given time $n$. In particular we define the last visit time $L(n)\equiv L(\xi,n)$ by:
$$L(n)=\max \{k\leq n: \xi\in B_{k}\},$$
and state the following result concerning the asymptotics of $L(n)$ relative to $n$.
\begin{lemma}\label{lem.visit}
Suppose that $(B_n)$ is a sequence of sets, and
suppose $\xi\in\limsup B_n$.
Let 
$S_n(\xi)=\sum_{k=1}^{n}\mathds{1}_{B_k}(\xi)$
and $E_n= \sum_{k=1}^n \mu(B_k)$ with $E_n\to\infty$. Suppose that there exists $\beta\in(0,1)$
such that
\begin{equation*}
    S_n(\xi)=E_n + \mathcal{O}\left( E_{n}^{\beta}\right),\quad (n\to\infty).
\end{equation*}
Then we have the following cases:
\begin{enumerate}
\item[(i)] Suppose that $\mu(B_n)=n^{-\gamma}$ for $\gamma\in(0,1)$,
then $L(n)\sim n$.
\item[(ii)] Suppose that $\mu(B_n)=n^{-1}(\log n)^{\gamma}$ and $\gamma>0$. If $\gamma\beta+\beta-\gamma<0$, then $L(n)\sim n$. If instead $\gamma\beta+\beta-\gamma>0$,
then there exist constants $\gamma',c >0$ such that
$L(n)\geq n\exp\{-c(\log n)^{\gamma'}\}$.
\item[(iii)] Suppose that $\mu(B_n)=n^{-1}$, then almost surely $L(n)\geq n\exp\{-c(\log n)^{\beta}\}$. 
\end{enumerate}
\begin{remark}
Lemma \ref{lem.visit} gives information on how quickly
$\mu(B_n)$ are can go to zero, but maintain $L(n)\sim n$ as $n\to\infty$. Clearly, as we approach the boundary of summability versus non-summability for $E_n$, we expect
the asymptotic lower bounds achievable for $L(n)$ to be quite weak. This is explicitly demonstrated in item (iii), and can be similarly demonstrated in item (ii) by extending the proof argument (below) to the case $\gamma\in(-1,0)$.
\end{remark}

\end{lemma}

\begin{proof}
By definition of $L(\xi,n)$, we have
$S_n(\xi)=S_{L(n)}(\xi)$. This leads to the inequality
\begin{align}\label{En_equation}
    E_n-E_{L(n)} \leq 2 E^{\beta}_n,
\end{align}
and hence $E_{L(n)}\geq E_n-2E^{\beta}_{n}.$ We now consider each item in turn.
For item (i), we have $\mu(B_n)=n^{-\gamma}$, and so
$E_n\sim n^{1-\gamma}.$ Via equation \eqref{En_equation}, this leads to the bound for $L(n)$
\begin{equation*}
L(n)^{1-\gamma}\geq (1+o(1))\left(n^{1-\gamma}-2n^{\beta(1-\gamma)}\right),
\end{equation*}
with the $o(1)$ term tending to zero as $n\to\infty$.
We can invert for $L(n)$, with the asymptotics preserved. Since $\beta<1$, and $\gamma\in(0,1)$, we obtain $L(n)\sim n$.

Now consider case (ii). In this case we have
$E_n\sim (\log n)^{1+\gamma}$, and hence $L(n)$ satisfies
\begin{equation*}
    (\log L(n))^{\gamma+1} \geq \left((\log n)^{\gamma+1}- 2(\log n)^{(\gamma+1)\beta}\right)(1+o(1)) .
    \end{equation*}
Hence, by inversion, and then extracting logarithmic terms we obtain
\begin{equation*}
\log L(n)\geq \log n \left(1-2(\log n)^{(\gamma+1)(\beta-1)}\right)^{\frac{1}{\gamma+1}}(1+o(1)).
\end{equation*}
Since $\beta<1$, a series expansion gives:
\begin{equation*}
\left(1-2(\log n)^{(\gamma+1)(\beta-1)}\right)^{\frac{1}{\gamma+1}}=1+c_1(\log n)^{\gamma_1}+O\left((\log n)^{2\gamma_1}\right),
\end{equation*}
with $\gamma_1=(\gamma+1)(\beta-1)<0$, and $c_1$ a constant.
Inverting for $L(n)$, we obtain
\begin{equation*}
    L(n) \geq n\exp\{-c_2(\log n)^{\gamma_1+1}\}), \\
\end{equation*}
with $c_2>0$. Since $\gamma\beta+\beta-\gamma<0$, we have $\gamma_1+1<0$. Hence we obtain $L(n)\sim n$ as $n\to\infty$. Otherwise, in the case
$\gamma\beta+\beta-\gamma+1>0$
we obtain a weaker asymptotic lower bound for $L(n)$ due
to the sub-polynomial factor $\exp\{-c_2(\log n)^{\gamma_1+1}\})$ tending to zero. 

Finally, for case (iii), we use the argument for case (ii), but now for $\gamma=0$. The asymptotic lower bound for $L(n)$ becomes
$n\exp\{-c(\log n)^{\beta}\}$, for some
$c>0$.
\end{proof}


\section{Mixing results for sequences}\label{prelim lemmas for hitting}
In this section we obtain bounds on the measure
$\mu\{X_n(\xi)\in A\}$ for interval sets $A$, and similarly bounds on the mixing rate
\begin{equation}\label{eq.mixing_rate_func}
    R_{n,m}(A,B):=| \mu(X_n^{-1}(A) \cap X_m^{-1}(B))- \mu(X_n^{-1}(A))\mu(X_m^{-1}(B)) |,
\end{equation}
with $X_n^{-1}(A):=\{ \xi: X_n(\xi) \in A\}$,
$A,B\subset[0,1]$ sub-intervals, and $n,m\in\mathbb{N}$.
The bounds on $R_{n,m}(A,B)$ will depend on the properties of the sets $A,B$, and also on $n,m$. Concerning $\mu\{\xi:X_n(\xi)\in A\}$, we have the following lemma.

\begin{figure}[ht]
    \caption{A plot of the map $X_4(\xi)$ for $\alpha=1.5$ along with the target $\left[\frac{1}{4}, \frac{1}{2}\right]$ in blue. Where the map meets the target projects down to the $\xi$ axis to form the preimage set $X_4^{-1}\left(\left[\frac{1}{4},\frac{1}{2} \right] \right)$.}
    \label{B_4 construction}
\begin{center}
\begin{tikzpicture}[scale=6]

    \draw[gray] (0,0) -- (1,0);
    \node at (1/2,-1/12) {\(\xi \)};
    \draw[gray] (0,0) -- (0,1); 
    \node at (-1/6,1/2) {\(X_n(\xi)\)};
    \draw[gray]  (0,1) -- (1,1);
    \draw[gray]  (1,0) -- (1,1);
    
    \draw (0,0) -- (16/81 ,1);
    \draw (16/81,0) --(16/81*2,1);
    \draw (16/81*2,0) --(16/81*3,1);
    \draw (16/81*3,0) --(16/81*4,1);
    \draw (16/81*4,0) --(16/81*5,1);
    \draw (16/81*5,0) --(1,81/16-5);

    \filldraw[blue, opacity=0.5] (0,1/4) rectangle (1,1/2);

    \draw[dashed] (4/81,0) -- (4/81,1/4);
    \draw[dashed] (8/81,0) -- (8/81,1/2);
    \draw[dashed] (20/81,0) -- (20/81,1/4);
    \draw[dashed] (24/81,0) -- (24/81,1/2);
    \draw[dashed] (36/81,0) -- (36/81,1/4);
    \draw[dashed] (40/81,0) -- (40/81,1/2);
    \draw[dashed] (52/81,0) -- (52/81,1/4);
    \draw[dashed] (56/81,0) -- (56/81,1/2);
    \draw[dashed] (68/81,0) -- (68/81,1/4);
    \draw[dashed] (72/81,0) -- (72/81,1/2);

    \draw[very thick,red] (4/81,0) -- (8/81,0);
    \draw[very thick,red] (20/81,0) -- (24/81,0);
    \draw[very thick,red] (36/81,0) -- (40/81,0);
    \draw[very thick,red] (52/81,0) -- (56/81,0);
    \draw[very thick,red] (68/81,0) -- (72/81,0);
\end{tikzpicture}
\end{center}
\end{figure}
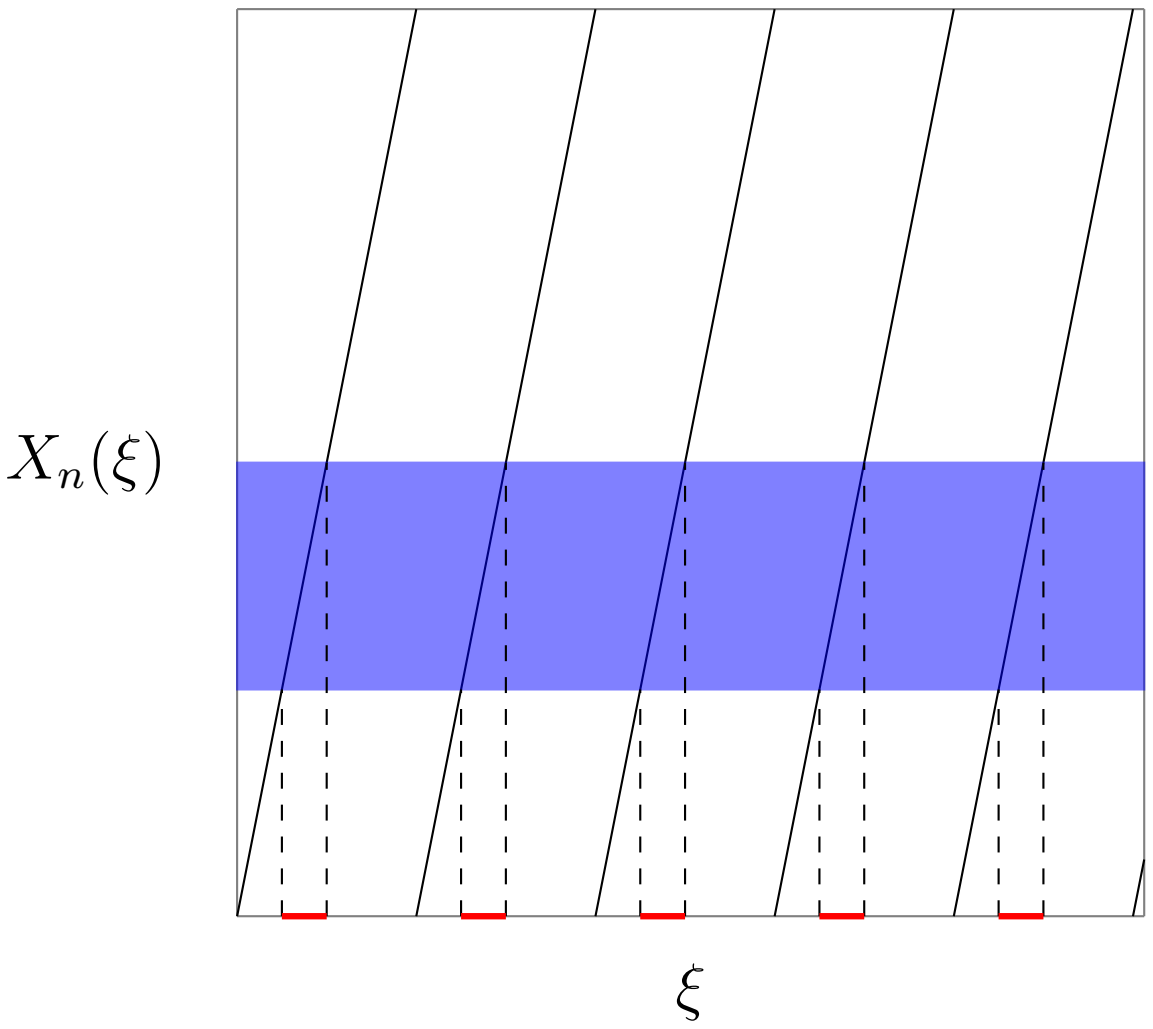

\begin{lemma}\label{Bn measure lemma}
     Consider the sequence $X_n(\xi)=\{\alpha^n\xi\}$, and let $0\leq a<b\leq 1.$ Then 
    \begin{equation}
         \lfloor \alpha^n \rfloor  \times \frac{b-a}{\alpha^n} \leq \mu(X_n^{-1}[a,b]) \leq (\lfloor \alpha^n \rfloor+1) \times \frac{b-a}{\alpha^n}. 
    \end{equation}
    Furthermore, the following limit holds:
    \begin{equation*}
        \lim_{n\to\infty} \mu(X_n^{-1}[a,b])= b-a.
    \end{equation*}
    
\end{lemma}

\begin{proof}
    Recall that $X_n^{-1}[a,b]=\{\xi\in[0,1]: \{\xi\alpha^n\}\in[a,b]\}$. Hence
    $$X^{-1}_n[a,b]=
    \bigcup_{k\geq 0}\{\xi\in[0,1]:\xi\alpha^n-k\in[a,b]\},$$
    and therefore
    $$X_n^{-1}[a,b]=[0,1]\cap\left( \bigcup_{0 \leq k \leq \lfloor \alpha^n \rfloor} \left[ \frac{a+k}{\alpha^n}, \frac{b+k}{\alpha^n}\right] \right).$$
    For $k\leq \lfloor \alpha^n\rfloor -1$, each interval within the union has measure $(b-a)/\alpha^n$, and there are $\lfloor \alpha^n \rfloor$ 
    such intervals. This gives 
    \begin{align}\label{lower bound 5.1}
    \mu\left(\bigcup_{0 \leq k < \lfloor \alpha^n \rfloor} \left[ \frac{a+k}{\alpha^n}, \frac{b+k}{\alpha^n} \right] \right) = (\lfloor \alpha^n \rfloor ) \times \frac{b-a}{\alpha^n}.
    \end{align}
    and establishes a lower bound for $\mu(X_n^{-1}[a,b])$. 
    In the case $k=\lfloor \alpha^n\rfloor$, the set
    $\{\xi\in[0,1]:\alpha^n\xi-\lfloor \alpha^n \rfloor\in [a,b]$ has measure bounded by
    $(b-a)/\alpha^n$. Hence, we obtain the upper bound
    \begin{align*}
        \mu(X_{n}^{-1}[a,b])\leq (\lfloor \alpha^n\rfloor +1)\frac{b-a}{\alpha^n}.
    \end{align*} \qedhere
\end{proof}

We now consider the mixing rate function
$R_{n,m}(A,B)$. Regarding $A$ and $B$, the sets we consider correspond to shrinking targets of the form
$A_n=[\zeta_n-r_n,\zeta_n+ r_n] \subseteq [0,1]$.
Here $r_n\to 0$, and $\zeta_n\in[0,1]$ are target centre(s). Our next result concerning the bounds for $R_{n,m}(A_n,A_m)$ does not require the target centres to be fixed.

\begin{figure}[ht]
    \caption{A plot of $X_n^{-1}(A_n)$ ($0 \leq n\leq 8$) for $\alpha=1.5$ and $A_n=\left[\frac{1}{4},\frac{1}{2}\right]$. Here we use dotted lines to denote where the `last interval' doesn't lie within $[0,1]$. }
    \label{B_n construction}
\begin{center}
    \begin{tikzpicture}
    \draw[very thick] (0,1) -- (12,1);
    \node[font=\small] at (0,1-1/4) {0};
    \node[font=\small] at (12,1-1/4) {1};

    \draw (3,0) -- (6,0);
    \node[font=\small] at (3,-1/3) {$\frac{1}{4}$};
    \node[font=\small] at (6,-1/3) {$\frac{1}{2}$};

    \draw (2,-1) -- (4,-1);
    \draw (10,-1) -- (12,-1);
    
     \node[font=\small] at (2,-1-1/3) {$\frac{1}{6}$};
     \node[font=\small] at (4,-1-1/3) {$\frac{1}{3}$};
     \node[font=\small] at (10,-1-1/3) {$\frac{5}{6}$};
     \node[font=\small] at (12,-1-1/3) {$1$};
    
    \draw (12/9,-2) -- (24/9,-2) (60/9,-2) -- (72/9,-2);
    \draw[thick, dotted] (12,-2) -- (10*12/9,-2);
    \node[font=\small] at (12/9,-2-1/3) {$\frac{1}{9}$};
    \node[font=\small] at (24/9,-2-1/3) {$\frac{2}{9}$};
    \node[font=\small] at (60/9,-2-1/3) {$\frac{5}{9}$};
    \node[font=\small] at (72/9,-2-1/3) {$\frac{6}{9}$};
    \node[font=\small] at (12,-2-1/4) {$1$};
    \node[font=\small] at (120/9,-2-1/3) {$\frac{10}{9}$};
    
    \draw (24/27,-3) -- (48/27,-3) (120/27,-3) -- (144/27,-3) (216/27,-3) -- (240/27,-3);
    \draw (26*12/27,-3) -- (12,-3);
    \draw[thick, dotted] (12,-3) -- (28*12/27,-3);
    \node[font=\small] at (24/27,-3-1/3) {$\frac{2}{27}$};
    \node[font=\small] at (48/27,-3-1/3) {$\frac{4}{27}$};
    \node[font=\small] at (120/27,-3-1/3) {$\frac{10}{27}$};
    \node[font=\small] at (144/27,-3-1/3) {$\frac{12}{27}$};
    \node[font=\small] at (216/27,-3-1/3) {$\frac{18}{27}$};
    \node[font=\small] at (240/27,-3-1/3) {$\frac{20}{27}$};
    \node[font=\small] at (26*12/27,-3-1/3) {$\frac{26}{27}$};
    \node[font=\small] at (28*12/27,-3-1/3) {$\frac{28}{27}$};

    \draw (48/81,-4) -- (96/81,-4)  (240/81,-4) -- (288/81,-4) (432/81,-4) -- (480/81,-4)  (624/81,-4) -- (672/81,-4) (816/81,-4) -- (864/81,-4);
    \draw[thick, dotted] (84*12/81,-4) -- (88*12/81,-4);
    \node[font=\small] at (48/81,-4-1/3) {$\frac{4}{81}$};
    \node[font=\small] at (96/81,-4-1/3) {$\frac{8}{81}$};
    \node[font=\small] at (240/81,-4-1/3) {$\frac{20}{81}$};
    \node[font=\small] at (288/81,-4-1/3) {$\frac{24}{81}$};
    \node[font=\small] at (432/81,-4-1/3) {$\frac{36}{81}$};
    \node[font=\small] at (480/81,-4-1/3) {$\frac{40}{81}$};
    \node[font=\small] at (624/81,-4-1/3) {$\frac{52}{81}$};
    \node[font=\small] at (672/81,-4-1/3) {$\frac{56}{81}$};
    \node[font=\small] at (816/81,-4-1/3) {$\frac{68}{81}$};
    \node[font=\small] at (864/81,-4-1/3) {$\frac{72}{81}$};
    \node[font=\small] at (84*12/81, -4-1/3) {$\frac{84}{81}$};
    \node[font=\small] at (88*12/81, -4-1/3) {$\frac{88}{81}$};
    
    \node at (-1/2,0) {$X_0^{-1}(A)$};
    \node at (-1/2,-1) {$X_1^{-1}(A)$};
    \node at (-1/2,-2) {$X_2^{-1}(A)$};
    \node at (-1/2,-3) {$X_3^{-1}(A)$};
    \node at (-1/2,-4) {$X_4^{-1}(A)$};

\foreach \n in {5,...,8}{
     \pgfmathtruncatemacro{\imax}{floor((3/2)^\n-1)}
    
    \foreach \i in {0,...,\imax}{
        \draw ({3*(1+4*\i)*(2/3)^\n}, {-\n})
             -- ({6*(1+2*\i)*(2/3)^\n}, {-\n});
       
    }

     \draw[thick, dotted] ({max(3*(1+4*(\imax+1))*(2/3)^\n,12)}, {-\n})
             -- ({max(6*(1+2*(\imax+1))*(2/3)^\n,12)}, {-\n});
    \draw  ({min(3*(1+4*(\imax+1))*(2/3)^\n,12)}, {-\n})
             -- ({min(6*(1+2*(\imax+1))*(2/3)^\n,12)}, {-\n});
}

\node at (-1/2,-5) {$X_5^{-1}(A)$};
\node at (-1/2,-6) {$X_6^{-1}(A)$};
\node at (-1/2,-7) {$X_7^{-1}(A)$};
\node at (-1/2,-8) {$X_8^{-1}(A)$};

    \end{tikzpicture}
\end{center}
\end{figure}
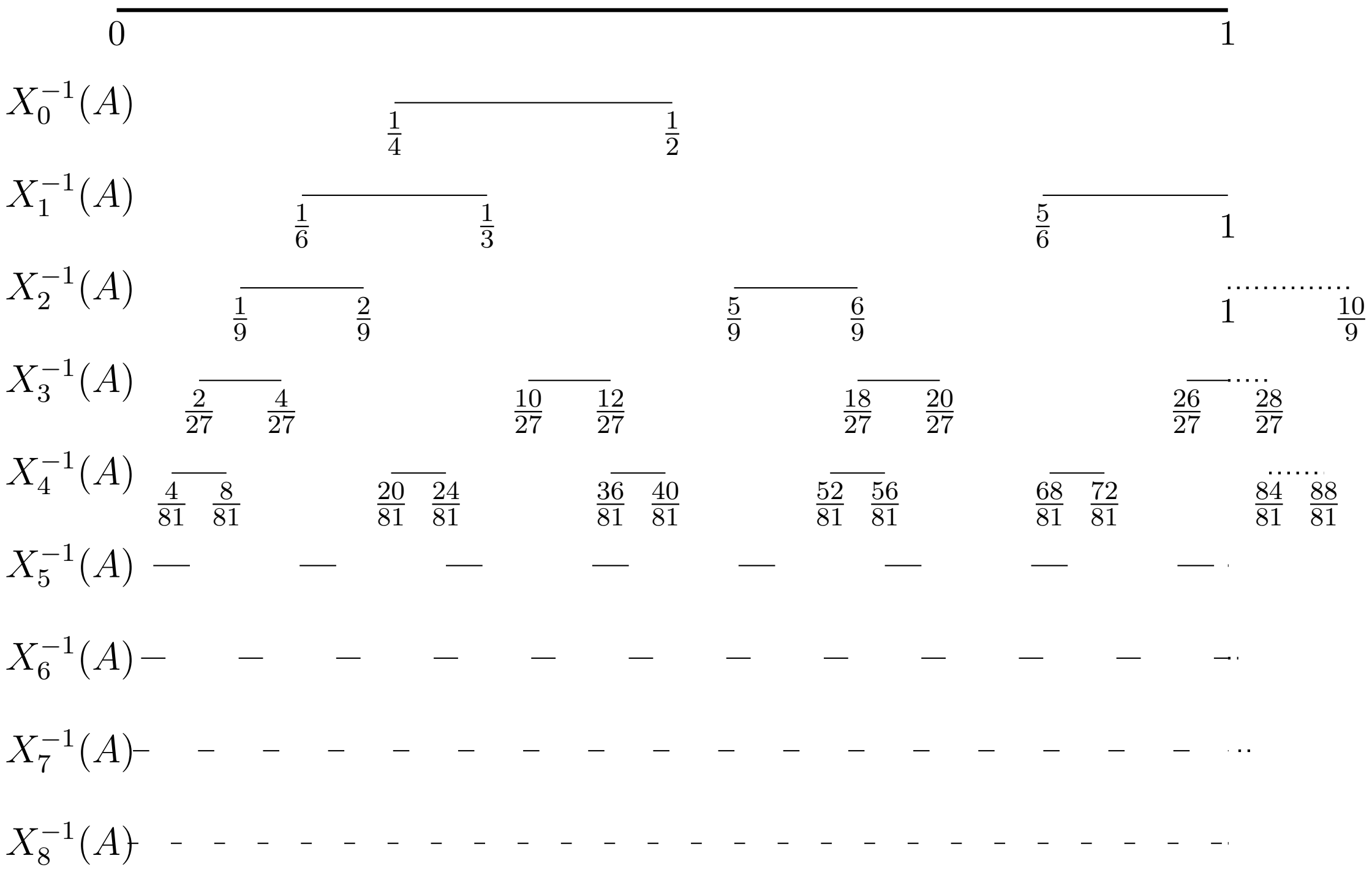

\begin{figure}[h]
    \caption{Diagram to aid the proof of the Lemma \ref{near independence general case} showing $X_n^{-1}(A_n)$ for $\alpha=1.5$ and $n=3,7$ and $A_n=\left[\frac{1}{4},\frac{3}{4}\right]$. We use dotted lines to denote where the `last intervals' do not lie entirely within $[0,1]$.}
    \label{B_n construction2}
\begin{center}
    \begin{tikzpicture}
\draw[very thick] (0,0.5) -- (12,0.5);
    \node[font=\small] at (0,1.5-2/3) {0};
    \node[font=\small] at (12,1.5-2/3) {1};

  \draw [blue,thick ,decorate,decoration={brace,amplitude=8pt}] ({(3+12*1)*(2/3)^3},-0.9)  -- +({6*(2/3)^3},0) node [blue,midway,above=6pt, font=\normalsize] {$\frac{2r_n}{\alpha^n}$};

  \draw [blue,thick ,decorate,decoration={brace,amplitude=8pt}] ({(3+12*3)*(2/3)^3},-0.9)  -- +({(2/3)^2},0) node [blue,midway,above=6pt, font=\normalsize] {$\frac{d}{\alpha^n}$};

\foreach \n in {3}{
     \pgfmathtruncatemacro{\imax}{floor((3/2)^\n-1)}
    
    \foreach \i in {0,...,\imax}{
        \draw ({(3+12*\i)*(2/3)^\n}, {-1})
             -- ({(9+12*\i)*(2/3)^\n}, {-1});
       
    }
     \draw[thick, dotted] ({max((3+12*(\imax+1))*(2/3)^3,12)}, {-1})
             -- ({max((9+12*(\imax+1))*(2/3)^3,12)}, {-1});
    \draw  ({min((3+12*(\imax+1))*(2/3)^3,12)}, {-1})
             -- ({min((9+12*(\imax+1))*(2/3)^3,12)}, {-1});
}

\foreach \n in {7}{
     \pgfmathtruncatemacro{\imax}{floor((3/2)^\n-1)}
    
    \foreach \i in {0,...,\imax}{
        \draw ({(3+12*\i)*(2/3)^\n}, {-2})
             -- ({(9+12*\i)*(2/3)^\n}, {-2});

\draw [blue,thick ,decorate,decoration={brace,amplitude=8pt}] ({(9+12*1)*(2/3)^\n},-2.1)  -- +(-{6*(2/3)^\n},0) node [blue,midway,below=6pt, font=\normalsize] {$\frac{2r_n}{\alpha^n}$};

\draw [blue,thick ,decorate,decoration={brace,amplitude=8pt}] ({(9+12*6)*(2/3)^\n},-2.1)  -- +(-{12*(2/3)^\n},0) node [blue,midway,below=6pt, font=\normalsize] {$\frac{1}{\alpha^n}$};
    }

     \draw[thick, dotted] ({max((3+12*(\imax+1))*(2/3)^\n,12)}, {-2})
             -- ({max((9+12*(\imax+1))*(2/3)^\n,12)}, {-2});
    \draw  ({min((3+12*(\imax+1))*(2/3)^\n,12)}, {-2})
             -- (({min((9+12*(\imax+1))*(2/3)^\n,12)}, {-2});
}

    \end{tikzpicture}
\end{center}
\end{figure}
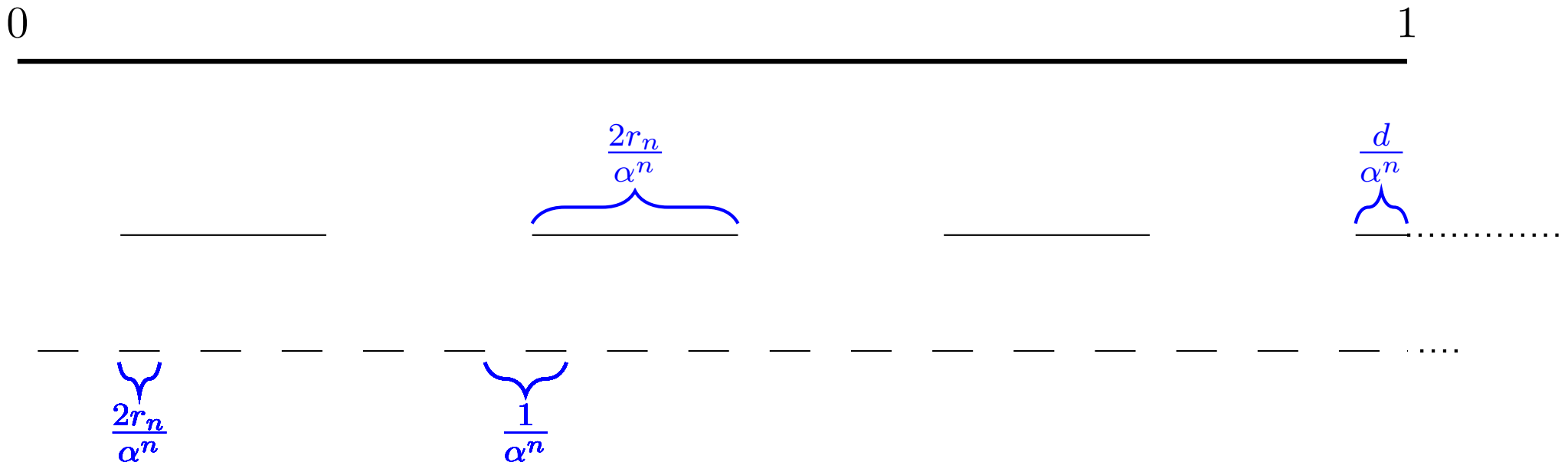

\begin{lemma}\label{near independence general case}
     Consider a point sequence $\zeta_n\in[0,1]$, and a real-valued sequence $r_n\to 0$. Let $(A_n)$ denote the sequence of interval given by $A_n=[\zeta_n-r_n,\zeta_n+r_n].$ Suppose
     that $X_n(\xi)=\{\xi \alpha^n\}$. Then for $n >m$ we have
\begin{equation}\label{eq.mixing_Xn}
    R_{n,m}(A_n,A_m) \leq \frac{C r_n}{\alpha^{n-m}}, 
\end{equation}
for some $C>0$.
\end{lemma}

\begin{proof}
For the sequence $(A_n)$, consider 
$X^{-1}_m(A_m)$. This corresponds to the
set $\{\xi\in[0,1]: X_n(\xi)\in A_m\}$. We can therefore write $X^{-1}(A_m)$ as the disjoint union 
$$X^{-1}_m(A_m)=\left(\bigcup_{k=1}^{\lfloor \alpha^m\rfloor}A^{(k)}_m\right)\cup A^{*}_m,$$
with $\alpha^mA^{(k)}_m\mod 1=A_m$ and
$\alpha^{m}A^{*}_m\subset A_m$.  

To obtain the mixing result of equation \eqref{eq.mixing_Xn}, we first estimate
the product of the two measures
$\mu(X^{-1}(A_m))$ and $\mu(X^{-1}(A_n)$.
Applying Lemma \ref{Bn measure lemma}, we obtain
\begin{equation}
\mu(X^{-1}_m(A_m))=\frac{2r_m(\lfloor\alpha^m\rfloor+\epsilon_1)}{\alpha^m},\quad
\mu(X^{-1}_n(A_n))=\frac{2r_n(\lfloor\alpha^n\rfloor+\epsilon_2)}{\alpha^n},
\end{equation}
with $\epsilon_1,\epsilon_2\in[0,1]$. These latter constants arise from the contribution of 
$\mu(A^{*}_m)$ and $\mu(A^{*}_n)$ respectively.
Overall, we obtain
\begin{equation}\label{eq.Xn_prod}
\mu(X^{-1}_m(A_m))\mu(X^{-1}_n(A_n))
=\frac{2r_m(\lfloor\alpha^m\rfloor+\epsilon_1)}{\alpha^m}\cdot \frac{2r_n(\lfloor\alpha^n\rfloor+\epsilon_2)}{\alpha^n}.
\end{equation}

for $n>m$, We now consider $X_n^{-1}(A_n)\cap X_m^{-1}(A_m)$, and the corresponding measure. 
Recalling that $X^{-1}_m(A_m)$ can be written as a disjoint union of sets of the form $A^{(k)}_m$,
we consider $X_n^{-1}(A_n)\cap X_m^{-1}(A^{(k)}_m)$
for some $0\leq k\leq \lfloor \alpha^m\rfloor$.
The set $X_n^{-1}(A_n)$ can also be written as a disjoint union of sets of the form $A^{(j)}_n$,
with $0\leq j\leq \lfloor \alpha^n\rfloor$, including also the edge set $A^{*}_n$. 
We note that $\mu(A^{(j)}_n)=2r_n/\alpha^n$,
while $\mu(A^{*}_n)=2\epsilon_2r_n/\alpha^n$.

The centres of $A^{(j)}_n$ are equally spaced part by distance $1/\alpha^n$. Hence, by the pigeon-hole principle, at most $\lfloor |A^{(k)}_m|\alpha^{n}\rfloor +1$ of the sets of type $A^{(j)}_n$  intersect $A^{(k)}_m$ (either fully or partially). Similarly, at least $\lfloor |A^{(k)}_m|\alpha^{n}\rfloor$ sets of type $A^{(j)}_n$ intersect $A^{(k)}_{m}$, with $\lfloor |A^{(k)}_m|\alpha^{n}\rfloor-2$ such sets guaranteed to have full intersection, i.e., $A^{(j)}_n\cap A^{(k)}_m=A^{(j)}_n$.   

Hence, for $0\leq k\leq \lfloor\alpha^m\rfloor$, 
we have
\begin{equation}
(\lfloor |A^{(k)}_m|\alpha^{n}\rfloor -2)\frac{2r_n}{\alpha^n}\leq
\mu(X^{-1}(A_n)\cap A^{(k)}_m)\leq 
(\lfloor |A^{(k)}_m|\alpha^{n}\rfloor +1)\frac{2r_n}{\alpha^n},
\end{equation}
where the counting factor $-2$ in the lower bound comes from the fact that the edge case sets of type $A^{(j)}_n$ need not fully cross $A^{(k)}_m$, and we ignore
their measure contribution. This lower bound estimate can be further improved using additional pigeon-hole arguments, but the current bound is sufficient 
for our purposes. 

Now as $|A^{(k)}_m|=\frac{2r_m}{\alpha^m}$ observe that $2r_m\alpha^{n-m}-1\leq 
\lfloor |A^{(k)}_m|\alpha^{n}\rfloor\leq 2r_m\alpha^{n-m},$ with a similar estimate
holding for $A^{*}_m$. This leads to the following upper bound
\begin{equation}\label{eq.Xn_U}
\begin{split}
\mu(X^{-1}_n(A_n)\cap X^{-1}(A_m))
&\leq \mu(X^{-1}(A_n)\cap A^{*}_m)
+\sum_{k=1}^{\lfloor\alpha^m\rfloor}
\mu(X^{-1}(A_n)\cap A^{(k)}_m)\\
&\leq \left(\epsilon_1\frac{2r_m}{\alpha^{m}}+\frac{1}{\alpha^n} \right)(2r_n)+
\left(\frac{2r_m}{\alpha^{m}} +\frac{1}{\alpha^n} \right)(2r_n)
\lfloor \alpha^m\rfloor.
\end{split}
\end{equation}
The corresponding lower bound is
\begin{equation}\label{eq.Xn_L}
\mu(X^{-1}_n(A_n)\cap X^{-1}(A_m))
\geq \left(\epsilon_1\frac{2r_m}{\alpha^{m}} -\frac{3}{\alpha^n}\right)(2r_n)+
\left(\frac{2r_m}{\alpha^{m}} -\frac{3}{\alpha^n}\right)(2r_n)\lfloor \alpha^m\rfloor.
\end{equation}
We now use equations \eqref{eq.Xn_prod}, \eqref{eq.Xn_U}
and \eqref{eq.Xn_L} to obtain a bound of the form
$$R_{n,m}(A_n,A_m)\leq\max\{\mathcal{A},\mathcal{B}\}.$$
Here $\mathcal{A},\mathcal{B}$ are positive expressions depending on $n,m, r_n$ and $r_m$ to be determined.
To obtain $\mathcal{A}$, we use the upper bound
for $\mu(X_n^{-1}(A_n) \cap X_m^{-1}(A_m))$ via equation
\eqref{eq.Xn_U}, and the lower bound
for $\mu(X_m^{-1}(A_m))\mu(X_n^{-1}(A_n))$ via
equation \eqref{eq.Xn_prod}. Within, we take
$\epsilon_2=0$ and also use $\lfloor \alpha^n\rfloor\geq \alpha^n-1$. This gives
\begin{equation}
\begin{split}
\mathcal{A} &=\left(\epsilon_1\frac{2r_m}{\alpha^{m}}+\frac{1}{\alpha^n}\right)(2r_n)+
\left(\frac{2r_m}{\alpha^{m}} +\frac{1}{\alpha^n}\right)(2r_n)\lfloor \alpha^m\rfloor-\frac{(\lfloor\alpha^m\rfloor+\epsilon_1)(2r_m)}{\alpha^m}\left(1-\frac{1}{\alpha^n}\right)(2r_n)
\\
&\leq \frac{2r_n}{\alpha^n}+\frac{\lfloor \alpha^m\rfloor r_n}{\alpha^n}+\frac{2r_m \lfloor \alpha^m\rfloor }{\alpha^m}\frac{2r_n}{\alpha^n}
+\epsilon_1\frac{4r_n r_m}{\alpha^{n+m}}.
\end{split}
\end{equation}
The leading term on the right hand side is of the 
order $r_n\alpha^{m-n}$. Similarly, to obtain
$\mathcal{B}$, we take the lower bound
for $\mu(X_n^{-1}(A_n) \cap X_m^{-1}(A_m))$ via equation
\eqref{eq.Xn_L}, and an upper bound
for $\mu(X_m^{-1}(A_m))\mu(X_n^{-1}(A_n))$ via
equation \eqref{eq.Xn_prod}. Within, we take 
$\epsilon_2=1$ and use 
$\lfloor\alpha^n\rfloor\leq\alpha^n$. Hence, we obtain
\begin{equation}
\begin{split}
\mathcal{B} &=\left|
\left(\epsilon_1\frac{2r_m}{\alpha^{m}} -\frac{3}{\alpha^n}\right)(2r_n)+\left(\frac{2r_m}{\alpha^{m}} -\frac{3}{\alpha^n}\right)(2r_n)\lfloor \alpha^m\rfloor
-\frac{2r_m(\lfloor\alpha^m\rfloor+\epsilon_1)}{\alpha^m}\left(1+\frac{1}{\alpha^n}\right)(2r_n)\right|
\\
&\leq \frac{6r_n}{\alpha^n}+\frac{6\lfloor \alpha^m\rfloor r_n}{\alpha^n}+\frac{2r_m\lfloor \alpha^m\rfloor}{\alpha^m}\frac{2r_n}{\alpha^n}
+\epsilon_1\frac{4r_nr_m}{\alpha^{n+m}}.
\end{split}
\end{equation}
The leading term on the right hand side is again of the 
order $r_n\alpha^{m-n}$. This completes the proof.

\end{proof}

\section{Proof of Theorem \ref{thm.BC.motivation}}\label{Main proof section}
 We use the technical lemmas established in Section \ref{statements of proofs of auxiliary lemmas} as well as the lemmas in the prior subsection to establish the proofs of \ref{thm.BC.motivation}. We prove each claim in turn. We prove $(i)$ using the first Borel-Cantelli lemma combined with Lemma \eqref{Bn measure lemma}. Part $(ii)$ is proven by using Lemma $\eqref{Bn measure lemma}$ and Lemma $\eqref{near independence general case}$ to establish the conditions of Lemma $\eqref{SBC lemma}$, from here the result follows. The dimension results $(iii)$ and $(iv)$ follow by applying the Hausdorff-Cantelli lemma and Mass Transferrence Principle respectively to the system.
\begin{proof}[Proof of Theorem \ref{thm.BC.motivation}]
$(a)(i)$ Case $\sum_{n \in \mathbb{N}} r_n < \infty$. We begin by noting that for $A_n=[a_n-r_n,a_n+r_n]$, $\mu(A_n)=2r_n$. Then by Lemma \ref{Bn measure lemma} we have $\mu(X_n^{-1}(A_n)) \leq 2r_n\frac{\lfloor \alpha^n \rfloor+1}{\alpha^n} \leq 4r_n$

Therefore we have $\sum_{n \in \mathbb{N}} \mu(X_n^{-1}(A_n)) <\infty$,  and by the first Borel-Cantelli lemma
\begin{align*}
  \mu \left(  \limsup_{n \rightarrow \infty} X_n^{-1}(A_n) \right)=0
\end{align*}
which concludes the proof of this case.

$(a)(ii)$ Case $\sum_{n \in \mathbb{N}} r_n =\infty$. The proof proceeds by verifying the conditions of Lemma \ref{SBC lemma}, noting here that the $\alpha$ in the statement of the Lemma corresponds to the $\alpha$ in the base of the exponent in the sequence $\left\{ \xi \alpha^n \right\}$.
    As in the hypothesis of Theorem \ref{thm.BC.motivation}, we let $A_n=[a_n-r_n,a_n+r_n]$, thus $\mu(A_n)=2r_n$. 

    Letting $H_n=  {X_n^{-1}(A_n)}$ and $\Psi_n=2r_n$, we note that the `near' measure preserving and mixing (Lemma \ref{Bn measure lemma} and Lemma \ref{near independence general case})
    can be applied here, to yield
\begin{align}
        |\mu(H_n)-\Psi_n| &\leq \frac{2 \Psi_n}{\alpha^n} ~ \text{for all } n \in \mathbb{N},  \\
        |\mu(H_n \cap H_m)-\mu(H_n)\mu(H_m)| &\leq \frac{4 \Psi_n}{\alpha^{n-m}} ~ \text{for all } m,n \in \mathbb{N} \text{ with } m<n. 
    \end{align}

    Then we have, for almost every $\xi \in \Omega $: \begin{align}
    \lim_{n \rightarrow \infty} \frac{\sum_{k=1}^n \mathds{1}_{H_k}(\xi)}{\sum_{k=1}^n \mu(H_k)}=\lim_{n \rightarrow \infty} \frac{\sum_{k=1}^n \mathds{1}_{H_k}(\xi)}{\sum_{k=1}^n \Psi_k} =1 ~.
\end{align}

Moreover, we have the following asymptotic bound for almost every $\xi$:
\begin{align}
    \sum_{k=1}^n \mathds{1}_{H_k}(\xi)
    &= \sum_{k=1}^n \mu(H_k)+ \mathcal{O}\left( \left(\log \left(  \sum_{1 \leq k \leq n} \Psi_k \right) \right)^{\frac{3}{2}+ \epsilon}  \left( \sum_{1 \leq k \leq n} \Psi_k \right)^{\frac{1}{2}} \right).
\end{align}

Noting that 
\begin{align*}
    \sum_{k=1}^n \mathds{1}_{H_k}(\xi)= \sum_{k=1}^n\mathds{1}_{A_k}(\{\xi\alpha^k\}),
\end{align*}
we have the final result that
for almost every $\xi \in [0,1] $: \begin{align}
    \lim_{n \rightarrow \infty} \frac{\sum_{k=1}^n\mathds{1}_{A_k}(\{\xi\alpha^k\})}{\sum_{k=1}^n 2r_k} =1 ~.
\end{align}

$(b)(i)$ Case: $\sum_{n=1}^\infty f \left(\frac{2r_n}{\alpha^n}\right)\alpha^n< \infty$. Appealing to our prior discussions and Lemma \ref{Bn measure lemma}, we note that $X_n^{-1}(A_n)$ can itself be covered by $ \lceil \alpha^n \rceil$ intervals of width $\frac{2r_n}{\alpha^n}$. Using these covers, we construct a new sequence $(\tilde{B}_i)_{i \in \mathbb{N}}$ of intervals. For each $n \in \mathbb{N}$ we may enumerate the intervals covering $X_n^{-1}(A_n)$ and then constructing $\tilde{B}_i$ by listing all the consistent intervals of the covering of $X_1^{-1}(A_1)$, then the intervals covering $X_2^{-1}(A_2)$, etc. That is $\tilde{B}_1$ will be the first interval of $X_1^{-1}(A_1)$, $\tilde{B}_2$ will be the next interval and so on until the final interval of $X_1^{-1}(A_1)$. Then, the subsequent $\tilde{B}_n$ will be the first interval of $X_2^{-1}(A_2)$ and we continue the process again. This ensures that $(\Tilde{B}_i)_{i \in \mathbb{N}}$ is a sequence of intervals and each covering of $X_n^{-1}(A_n)$ contributes each of its constituent intervals exactly once. Then we note that, as this is a cover,
\begin{align*}
     \limsup_{n \rightarrow \infty}  X_n^{-1}(A_n)  \subseteq \limsup_{i \rightarrow \infty}  \Tilde{B}_i\implies\mathcal{H}_\delta^s\left(\limsup_{n \rightarrow \infty}  X_n^{-1}(A_n) \right) \leq \mathcal{H}_\delta^s\left(\limsup_{i \rightarrow \infty}  \Tilde{B}_i\right) .
\end{align*}

For any $N \in \mathbb{N}$ we can naturally cover the limsup of $X_n^{-1}(A_n)$ as follows:
\begin{align}\label{hausdorff cover}
    \limsup_{n \rightarrow \infty}  X_n^{-1}(A_n)  \subseteq \limsup_{i \rightarrow \infty} \Tilde{B}_i \subseteq \bigcup_{i \geq N} \Tilde{B}_i .
\end{align}
From the assumption of the convergence of the measure we have the following bound:
\begin{align*}
    \sum_{i=1}^\infty f(d(\Tilde{B}_i)) \leq \sum_{i=1}^\infty f \left(\frac{2r_n}{\alpha^n}\right)(\alpha^n+1) \leq 2\sum_{i=1}^\infty f \left(\frac{2r_n}{\alpha^n}\right)\alpha^n< \infty
\end{align*}

Hence, using the Hausdorff-Cantelli Lemma (Lemma \ref{hausdorfcantellilemma}) we see that
\begin{align*}
    \mathcal{H}^f \left( \limsup_{i \rightarrow \infty} \Tilde{B_i}\right) =0.
\end{align*}

$(b)(ii)$ Case: $\sum_{n=1}^\infty f \left(\frac{2r_n}{\alpha^n}\right)\alpha^n= \infty$:
We begin the theorem by noticing that for a given sequence of target sets $A_n=[a_n-r_n,a_n+r_n]$, the preimages under $X_n$ can be written as a disjoint union of closed balls:

\begin{align}
    \xi \in X_n^{-1}(A_n)= X_n^{-1}[a_n-r_n,a_n+r_n] &\iff \xi \in \bigcup_{0 \leq k \leq \lfloor \alpha^n \rfloor} \left[ \frac{a_n-r_n+k}{\alpha^n}, \frac{a_n+r_n+k}{\alpha^n} \right] \cap [0,1] \notag\\ 
    &\iff  \xi \in \bigcup_{0 \leq k \leq \lfloor \alpha^n \rfloor} B \left(\frac{a_n+k}{\alpha^n}, \frac{r_n}{\alpha^n} \right) \cap[0,1]. \label{original ball inclusion}
\end{align}

    As in the convergent case, we seek to construct a sequence $(B_i)_{i \in \mathbb{N}}$ by enumerating each ball in  $X_n^{-1}(A_n)$ using the indexing as in \eqref{original ball inclusion} and listing all the constituent closed balls of the covering of $X_1^{-1}(A_1)$, then the balls in  $X_2^{-1}(A_2)$ and so on. This ensures that $(B_i)_{i \in \mathbb{N}}$ contains each interval and is a sequence of closed balls. We note that we may consider the last ball in the set preimage (the one corresponding to the index $k=\lfloor \alpha^n \rfloor$) to be of full size $2r_n$ as it will not influence the resulting limsup dimension.

We define the sequence $\tilde{A}_n$ to be the suitably rescaled targets as follows:
\begin{align*}
    \Tilde{A}_n= \left[a_n-\alpha^nf\left(\frac{r_n}{\alpha^n}\right),a_n+\alpha^nf\left(\frac{r_n}{\alpha^n}\right) \right].
\end{align*}
And see that a point lying in the preimage under $X_n$ of this set satisfies
\begin{align}\label{shrunken ball inclusion}
   \xi \in X_n^{-1}(\tilde{A}_n)=  X_n^{-1}\left[a_n-\alpha^nf\left(\frac{r_n}{\alpha^n}\right),a_n+\alpha^nf\left(\frac{r_n}{\alpha^n}\right) \right] \notag \\ \iff \xi \in  \bigcup_{0 \leq k \leq \lfloor \alpha^n \rfloor} B \left(\frac{a_n+k}{\alpha^n},  f\left(\frac{r_n}{\alpha^n}\right) \right) \cap[0,1].
\end{align}


We do the same procedure of constructing a sequence of balls $(B_i)_{i \in \mathbb{N}}$ from the sets $X_n^{-1}(A_n)$, to construct the sequence $(\tilde{B}_i)_{i \in \mathbb{N}}$ from the closed balls in the preimages of $X_n^{-1}(\tilde{A}_n)$. We see that from the assumption ($\sum_{i=1}^\infty f \left(\frac{2r_n}{\alpha^n}\right)\alpha^n= \infty$), the sum of the radii of the targets $\Tilde{A}_n$ diverge. We then may apply part $(ii)$ of this Theorem to these sets to deduce that the sequence $X_n^{-1}(\tilde{A}_n)$ has the strong Borel-Cantelli property. Furthermore, a sequence of sets having the strong Borel-Cantelli property certainly implies the limsup has full measure, thus
\begin{align*}
    \mu\left( \limsup_{n \rightarrow \infty} X_n^{-1}\left[a_n-\alpha^nf\left(\frac{r_n}{\alpha^n}\right),a_n+\alpha^nf\left(\frac{r_n}{\alpha^n}\right) \right] \right)=\mu\left( \limsup_{n \rightarrow \infty} X_n^{-1}(\Tilde{A}_n) \right)=1.
\end{align*}
which in turn implies that the limsup of the sequence $(\tilde{B}_i)_{i \in \mathbb{N}}$ is of full measure.
By representing the sets $X_n^{-1}(A_n)$ as in \eqref{original ball inclusion} and $X_n^{-1}(\tilde{A}_n)$ as in \eqref{shrunken ball inclusion}, we see that the sets correspond to balls of the same centres with radii transformed by $f$. Specifically, this ensures $(\tilde{B}_i)_{i \in \mathbb{N}}$ is just the $f$ transformed version of $(B_i)_{i \in \mathbb{N}}$.
Thus we may write $(\tilde{B}_i)_{i \in \mathbb{N}}$ as $(B_i^f)_{i \in \mathbb{N}}$ Then we have shown that the limsup of $(B_i^f)_{i \in \mathbb{N}}$ has full measure and this implies for any ball $B \in [0,1]$,
\begin{align*}
    \mathcal{H}^1(B \cap \limsup_{i \rightarrow\infty} B_i^f)= \mathcal{H}^1(B \cap \limsup_{n \rightarrow\infty} X_n^{-1}(\Tilde{A}_n)) =1.
\end{align*}
Then applying the Mass Transference Principle, Theorem \ref{OG mass transferrence}
\begin{align*}
    \mathcal{H}^f \left(B \cap \limsup_{i \rightarrow\infty} B_i \right)= \mathcal{H}^f \left(B \cap \limsup_{n \rightarrow\infty} X_n^{-1}(A_n) \right)=\mathcal{H}^f(B).
\end{align*}
and specifically letting $B$ be $(0,1)$ we achieve the result
\begin{align*}
    \mathcal{H}^f \left( \limsup_{n \rightarrow\infty} X_n^{-1}(A_n)  \right)= \mathcal{H}^f(0,1).
\end{align*}

\end{proof}

\section{Proof of Theorem \ref{thm.eah} and Corollary \ref{cor.eah}} \label{section EAH}

\begin{proof}[Proof of Theorem \ref{thm.eah}]
We prove Theorem \ref{thm.eah} as follows. First, by
Theorem \ref{thm.BC.motivation} we have the following asymptotic
relationship between $S_n$ and $E_n$:
\begin{align}\label{rephrasing_SBC}
    S_n=E_n + \mathcal{O}\left( \left(\log \left(  E_n \right) \right)^{\frac{3}{2}+ \epsilon}  \left( E_n \right)^{\frac{1}{2}} \right),
\end{align}
with $\epsilon>0$ arbitrary.
We now consider targets $B_n=\{\xi:X_n(\xi)\in A_n\}$, and choose $r_n$ so that $\mu(B_n)\geq n^{-1}(\log n)^{\gamma}$ for some $\gamma>0$. From Lemma 
\ref{Bn measure lemma}, we deduce that $r_n\geq Cn^{-1}(\log n)^{\gamma}$, for some
$C>1$.
We now apply Lemma \ref{lem.visit} (item $(ii)$) to deduce the permitted range of $\gamma$ that ensures 
$L(n)\sim n$. From the inequality $\gamma\beta+\beta-\gamma<0$, we obtain
$$\gamma>\frac{\beta}{1-\beta}.$$
From equation \eqref{rephrasing_SBC}, the constant 
$\beta$ as introduced in Lemma \ref{lem.visit} satisfies $\beta>1/2$. Hence, we can take $\gamma>1$. Hence, given $n\geq 1$ it follows that there exists $k\leq n$ such that $\{\gamma^k\xi\}\in B_{L(n)}$, with $L(n)\sim n$.
It follows that $r_{L(n)}\geq C\frac{(\log n)^{\gamma}}{n}$. This completes the proof of the theorem.

\end{proof}

\medskip

\begin{proof}[Proof of Corollary \ref{cor.eah}]
To prove Corollary \ref{cor.eah}, we seek sequences
$u_n$ and $v_n$ such that
\begin{equation*}
\mu\{ u_n<\min_{k\leq n-1}d(X_{n}(\xi),\zeta)<v_n\;
\text{ eventually } \}=1.
\end{equation*}
For the upper bound sequence $v_n$, we apply Theorem \ref{thm.eah}, and for any $\epsilon>0$ take the sequence
$v_n=n^{-1}(\log n)^{1+\epsilon}$.
For the almost sure lower bound sequence $u_n$, we apply the First Borel-Cantelli Lemma in conjunction with the following observation. In the case where $u_n\to 0$ monotonically,
we have
$$\mu\{m_n(\xi) <u_n\,\textrm{ infinitely often}\} =\mu\{X_n(\xi) <u_n\,\textrm{ infinitely often}\}.$$

Hence, if $\sum_{n}u_n<\infty$ it follows that
$\mu\{m_n(\xi) <u_n\,\textrm{ infinitely often}\}=0$, and hence
$\mu\{m_n(\xi) >u_n\,\textrm{ eventually}\}=1$.
This completes the proof of Corollary \ref{cor.eah}. 
\end{proof}
 
\section{Proof of Theorem \ref{thm.hitting}} \label{hitting time section}

To prove Theorem \ref{thm.hitting}, we make use of a First Borel-Cantelli Lemma together with the radii bounds used to establish eventual upper bounds for the minimum $m_n(\xi)$. Recall here that
\begin{align*}
    m_n(\xi):=\min_{1 \leq k \leq n}d(X_k(\xi),\zeta)
\end{align*}
as defined in Section $\ref{EAH section}$ 
\begin{proof}
We begin with the following observation. Suppose
that $m_n(\xi)> r$, then $\tau_{B(\zeta,r)}(\xi)>n$ (and conversely).

Consider the sequence $r_{n}=\frac{1}{n(\log n)^2}$. Then by the First Borel-Cantelli Lemma with Lemma $\eqref{Bn measure lemma}$, it follows that for Lebesgue almost every $\xi$, there exists $n_0$ such that for all $n\geq n_0$ we have $m_n(\xi)>r_n$, and hence
$\tau_{B(\zeta,r_n)}(\xi)>n$. 
Similarly, by Theorem \ref{thm.eah}, by going along the sequence
$r_{n}'=\frac{(\log n)^3}{n}$, it follows that there exists $n_1$
(depending on $\xi$) such that for all $n\geq n_1$ we have $m_n(\xi)<r_n'$, and hence
$\tau_{B(\zeta,r_n')}(\xi)<n$. 

Using these bounds, we extend to all $r>0$ and claim that
\begin{equation}\label{eq.hit_time1}
\lim_{r\to 0}\frac{\log \tau_{B(\zeta,r)}(\xi)}{-\log r}=1.
\end{equation}
In the case of $r_{n}=\frac{1}{n(\log n)^2}$, we have $r_n/r_{n+1}\to 1$, and thus for $r$ small we can find $n \in \mathbb{N}$ such that $r\in[r_{n+1},r_n]$. Inverting for $n$ in terms of $r_n$ (and hence $r$), we obtain
$$n\sim \frac{1}{r}(|\log r|)^{-2},$$
noting that $\tau_{B(\zeta, r_n)}(\xi)>n$.
Similarly, in the case of $r_{n}=\frac{(\log n)^3}{n}$, we also have $r_n/r_{n+1}\to 1$, and thus we take $r\in[r_{n+1},r_n]$. Inverting for $n$ in terms of $r_n$ (and hence $r$), we obtain
$$n\sim \frac{|\log r|^3}{r},$$
noting that $\tau_{B(\zeta,r_n)}(\xi)<n$.
By taking logarithms, we see that equation \eqref{eq.hit_time1} holds.
This concludes the proof.

\end{proof}

\section{Return problems}\label{return time section}

We now discuss the similar but subtly different return problem. For $(r_n)_{n \in \mathbb{N}}$ a sequence of radii tending to 0. We obtain bounds for the Lebesgue measure of the following set
\begin{align*}
    E_n = \{\xi: d(\xi,X_n(\xi))< r_n\}=\{ \xi: X_n(\xi) \in B(\xi,r_n) \},
\end{align*}
and also the analogous mixing rate; 
\begin{align*}
    \tilde{R}_{n,m}= |\mu(E_n \cap E_m) -\mu(E_n) \mu(E_m)|.
\end{align*}


\begin{figure}[h]
    \caption{A plot of the map $X_4(\xi)$ for $\alpha=1.5$ along with the target $B(\xi,0.1)$ in blue. Where the map meets the target projects down to the $\xi$ axis to form the preimage set $E_4$.}
    \label{return map picture}
\begin{center}

\begin{tikzpicture}[scale=6]
    \draw[gray] (0,0) -- (1,0);
    \node at (1/2,-1/12) {\(\xi \)};
    \draw[gray] (0,0) -- (0,1); 
    \node at (-1/6,1/2) {\(X_n(\xi)\)};
    \draw[gray]  (0,1) -- (1,1);
    \draw[gray]  (1,0) -- (1,1);
    
    \draw (0,0) -- (16/81 ,1);
    \draw (16/81,0) --(16/81*2,1);
    \draw (16/81*2,0) --(16/81*3,1);
    \draw (16/81*3,0) --(16/81*4,1);
    \draw (16/81*4,0) --(16/81*5,1);
    \draw (16/81*5,0) --(1,81/16-5);

    \draw[very  thick] (0,0) -- (1,1);

    \filldraw[blue, opacity=0.5] (0,0) -- (0.1,0) -- (1,0.9) -- (1,1) -- (0.9,1)-- (0,0.1) -- cycle;

    \filldraw[blue, opacity=0.5] (0,1) -- (0.1,1) -- (0,0.9) --  cycle;

    \filldraw[blue, opacity=0.5] (1,0) -- (1,0.1) -- (0.9,0) --  cycle;

    \draw[dashed] (0.1 * 16/65,0) -- (0.1 * 16/65 ,0.1 * 16/65+0.1 );
    \draw[dashed] (1.1 * 16/65,0) -- (1.1 * 16/65 ,1.1 * 16/65+0.1 );
    \draw[dashed] (2.1 * 16/65,0) -- (2.1 * 16/65 ,2.1 * 16/65+0.1 );
    \draw[dashed] (3.1 * 16/65,0) -- (3.1 * 16/65 ,3.1 * 16/65+0.1 );

    \draw[dashed] (0.9 * 16/65,0) -- (0.9 * 16/65 ,0.9 * 16/65-0.1 );
    \draw[dashed] (1.9 * 16/65,0) -- (1.9 * 16/65 ,1.9 * 16/65-0.1 );
    \draw[dashed] (2.9 * 16/65,0) -- (2.9 * 16/65 ,2.9 * 16/65-0.1 );
    \draw[dashed] (3.9 * 16/65,0) -- (3.9 * 16/65 ,3.9 * 16/65-0.1 );

    \draw[very thick,red] (0,0) -- (0.1 * 16/65,0);
    \draw[very thick,red] (1.1 * 16/65,0) -- (0.9 * 16/65 ,0);
    \draw[very thick,red] (2.1 * 16/65,0) -- (1.9 * 16/65 ,0);
    \draw[very thick,red] (3.1 * 16/65,0) -- (2.9 * 16/65 ,0);
    \draw[very thick,red] (3.9 * 16/65,0) -- (1 ,0);
\end{tikzpicture}
\end{center}
\end{figure}
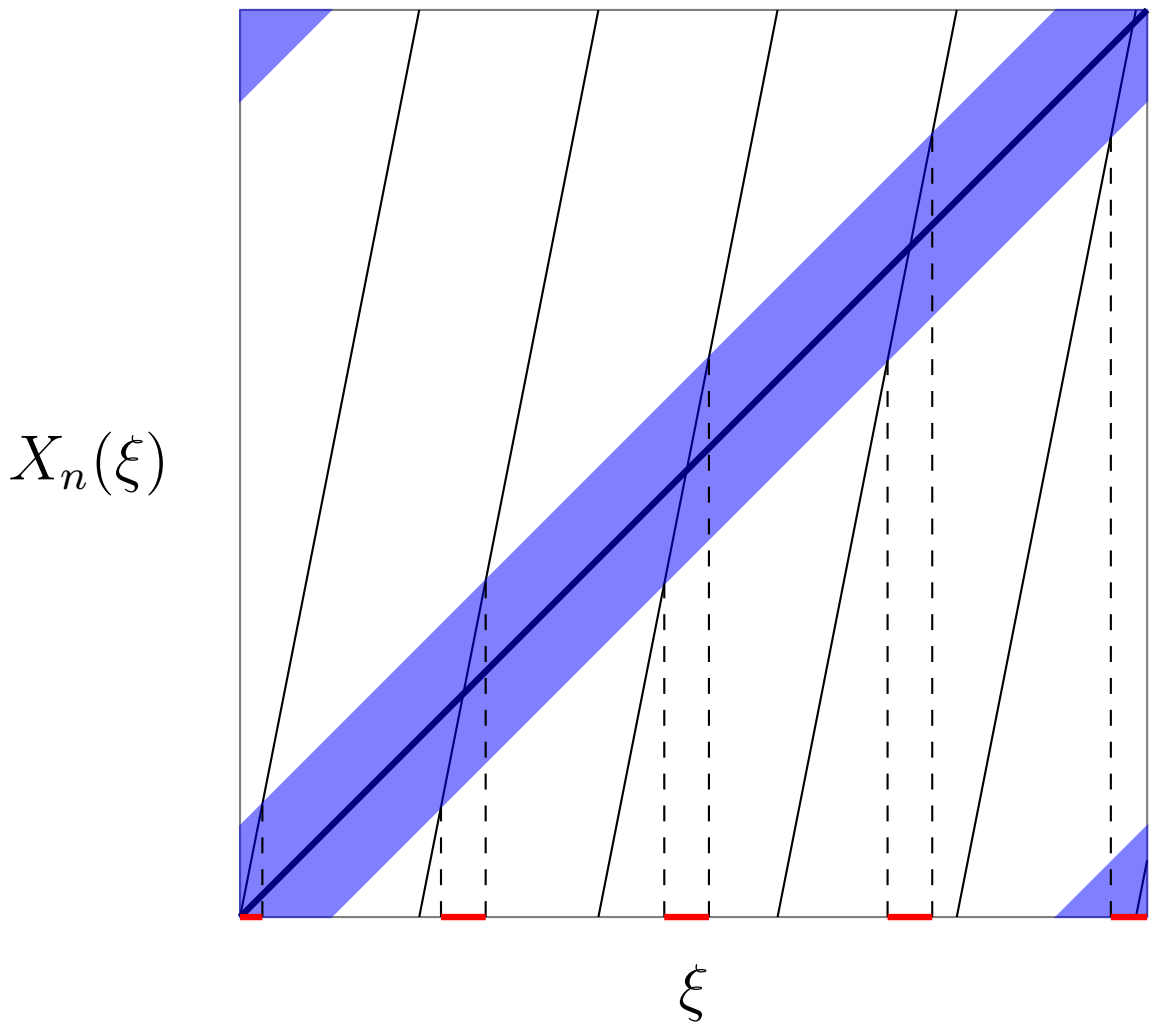


\begin{lemma}\label{nearly measure preserving for return}
    For $E_n$ as prescribed above and $r_n>0$ we attain the following bounds for $\mu(E_n)$:
    \begin{equation}\label{En initial measure}
        \frac{2 \lfloor \alpha^n \rfloor -1}{\alpha^n-1}\times r_n \leq \mu(E_n) \leq \frac{2\lfloor \alpha^n \rfloor}{\alpha^n-1} \times r_n.
        \end{equation}
        Moreover there exists a constant $c_1$ such that
        \begin{align*}
            \left| \mu(E_n)-2r_n \right| \leq c_1 \frac{r_n}{\alpha^n}.
        \end{align*}
\end{lemma}
In analogy to Lemma \ref{Bn measure lemma} for the hitting problem, we have the following result for the return problem.
\begin{proof}
Recalling that $ E_n =\{ \xi: X_n(\xi) \in B(\xi,r_n) \}$, we have 
$X_n(\xi)\in B(\xi,r_n)$ if and only if
$\xi \alpha^n - \xi \in \left[-r_n+k, r_n+k \right]$
for some $k \in \mathbb{N}$ and and $\xi \in [0,1]$.
Hence
$$ \xi \in \left[ 0, \frac{r_n}{\alpha^n-1} \right] \cup \bigcup_{1 \leq k \leq \lfloor \alpha^n \rfloor} \left[ \frac{-r_n+k}{\alpha^n-1}, \frac{r_n+k}{\alpha^n-1} \right],\quad(\xi\in[0,1]).$$

It is clear that this constitutes a union of disjoint intervals. The first $\lfloor \alpha^n \rfloor$ are completely contained in the $[0,1]$ interval.
Hence we have that they contribute a measure,
\begin{align}
    \mu \left( \left[ 0, \frac{r_n}{\alpha^n-1} \right] \cup \bigcup_{1 \leq k < \lfloor \alpha^n \rfloor} \left[ \frac{-r_n+k}{\alpha^n-1}, \frac{r_n+k}{\alpha^n-1} \right] \right) &= \frac{r_n}{\alpha^n-1} + (\lfloor \alpha^n \rfloor-1)\times \frac{2r_n}{\alpha^n-1} \notag \\
    &= \frac{r_n(2 \lfloor \alpha^n \rfloor-1)}{\alpha^n-1}. \label{lower bound for measure recurrence}
\end{align}
which provides the natural lower bound of $E_n$. The final interval can be bounded as follows
\begin{align*}
    \mu \left( \left[ \frac{-r_n+\lfloor \alpha^n \rfloor}{\alpha^n-1} , \frac{r_n+\lfloor \alpha^n \rfloor}{\alpha^n-1} \right] \cap [0,1] \right) \leq 1-\frac{-r_n+\lfloor \alpha^n \rfloor}{\alpha^n-1}&= \frac{\alpha^n- \lfloor\alpha^n \rfloor-1+r_n}{\alpha^n-1}  \\
&\leq \frac{r_n}{\alpha^n-1}. 
\end{align*}
which combined with \eqref{lower bound for measure recurrence} provides the upper bound.
    
By considering the difference between $2r_n$ and the upper and lower bounds found above we may see that
\begin{align*}
    \left|2r_n-\mu(E_n) \right| \leq 2r_n \left( \frac{1}{\alpha^n-1} \right) \leq 2r_n \frac{c_2}{\alpha^n},
\end{align*}
with $c_2=\frac{\alpha}{\alpha-1}$.
\end{proof}

As in the case for the hitting problem, we consider now the size of the quantity $\Tilde{R}_{n,m}$ and see that the measures of the intersection of $E_n$ and $E_m$ is closely approximated by the product of the measures of both sets. As this proof is so similar to Lemma $\ref{near independence general case}$ we omit some of the details for the sake of brevity.

\begin{lemma}\label{return mixing}
     For a sequence of radii $(r_n)_{n \in \mathbb{N}}$, and $E_n=\{ \xi: X_n(\xi) \in B(\xi,r_n)$. Then for $n>m$ we have
\begin{equation} \label{near independence general case for return}
   \tilde{R}_{n,m} \leq \frac{C r_n}{\alpha^{n-m}} 
\end{equation}
for some $C>0$.
\end{lemma}

\begin{proof}

In order to find bounds for the intersection of the sets $E_n$ and $E_m$ it suffices to find a suitable bound for the intersection of one of the intervals of $E_m$ with the intervals of $E_n$.

There are in effect three types of intervals of $E_m$ in terms of length.

The first, which is of length $\frac{r_m}{\alpha^m-1}$. By observing the number of the $E_n$ strips this can intersect with and the corresponding measure of intersection, $E_n$ can intersect with measure at least $\left \lfloor \frac{r_m}{\alpha^m-1} \times (\alpha^n-1) \right \rfloor \times \frac{2r_n}{\alpha^n-1}$  and at most $\left( \left \lfloor \frac{r_m}{\alpha^m-1} \times (\alpha^n-1)  \right \rfloor +1 \right) \times \frac{2r_n}{\alpha^n-1}$.

We now see that one of the `middle' $\lfloor \alpha^m \rfloor-1$ intervals in $E_m$ is of width $\frac{2r_m}{\alpha^m-1}$. By similar reasoning we have this can intersect with measure at least $\left \lfloor \frac{2r_m}{\alpha^m-1} \times (\alpha^n-1) \right \rfloor \times \frac{2r_n}{\alpha^n-1}$  and at most $\left \lfloor \frac{2r_m}{\alpha^m-1} \times (\alpha^n-1) +1 \right \rfloor \times \frac{2r_n}{\alpha^n-1}$.

If we then look at the `last interval' which needn't have the full $\frac{2r_m}{\alpha^m+1}$ measure. Let us suppose this has length $\frac{d}{\alpha^m+1}$ where $d$ lies in the range $[0,r_m]$. By similar reasoning this may intersect $E_n$ with measure at least $\left \lfloor \frac{d}{\alpha^m-1} \times (\alpha^n-1) \right \rfloor\times \frac{2r_n}{\alpha^n-1}$ and also at most $ \left( \left \lfloor \frac{d}{\alpha^m-1} \times (\alpha^n-1) \right \rfloor +1 \right) \times \frac{2r_n}{\alpha^n-1}$.

Upper bound:
As observed earlier $E_m$ will consist of $\lfloor \alpha^m \rfloor-1$ intervals all of length $\frac{2r_m}{\alpha^m-1}$ as well as the first `half' interval and final interval. Using the natural bound $x-1\leq \lfloor x \rfloor \leq x$ we establish the following bounds,
\begin{align}\label{En upper bound}
   \mu(E_n \cap E_m)&\leq \left( \lfloor \alpha^m \rfloor -1 \right) \times \left( \left\lfloor \frac{2r_m}{\alpha^m-1} \times (\alpha^n-1) \right\rfloor +1\right) \times \frac{2r_n}{\alpha^n-1}  \notag \\ 
   &+ \left( \left\lfloor \frac{r_m}{\alpha^m-1} \times (\alpha^n-1)+1 \right \rfloor +\left \lfloor \frac{d}{\alpha^m-1} \times (\alpha^n-1)+1 \right \rfloor \right) \times \frac{2r_n}{\alpha^n-1} \notag \\
    &\leq   \frac{ (4\lfloor \alpha^m \rfloor -2) r_nr_m }{\alpha^m-1} +\frac{2(\lfloor \alpha^m\rfloor +1)r_n}{\alpha^n-1}+ \frac{2dr_n}{\alpha^m-1}. 
\end{align}
We obtain a corresponding lower bound:
\begin{align}\label{En lower bound}
   \mu(E_n \cap E_m)&\geq \left( \lfloor \alpha^m \rfloor -1) \times \left( \left\lfloor \frac{2r_m}{\alpha^m-1} \times (\alpha^n-1) \right\rfloor \right) \right) \times \frac{2r_n}{\alpha^n-1}  \notag \\ 
   &+ \left( \left\lfloor \frac{r_m}{\alpha^m-1} \times (\alpha^n-1) \right \rfloor +\left \lfloor \frac{d}{\alpha^m-1} \times (\alpha^n-1) \right \rfloor \right) \times \frac{2r_n}{\alpha^n-1} \notag \\
    &\geq \frac{  (4 \lfloor \alpha^m \rfloor -2)r_nr_m }{\alpha^m-1} -\frac{2(\lfloor \alpha^m\rfloor +1) r_n}{\alpha^n-1}+ \frac{2dr_n}{\alpha^m-1}.
\end{align}
We deduce the following bounds for the product $\mu(E_n) \mu(E_m)$:
\begin{align}
    \mu(E_n) \mu(E_m) &\leq \left(\frac{ 2\lfloor\alpha^m\rfloor  -1}{\alpha^m-1}\times r_m+\frac{d}{\alpha^m-1} \right) \left( \frac{2 \lfloor \alpha^n \rfloor}{\alpha^n-1} \times r_n \right) \notag \\
    &= \frac{(4\lfloor \alpha^m \rfloor-2)  r_n r_m}{\alpha^m-1}+  \frac{(4\lfloor \alpha^m \rfloor-2) r_n r_m}{(\alpha^n-1)(\alpha^m-1)}+ \frac{2dr_n}{\alpha^m-1} +\frac{2d r_n}{(\alpha^n-1)(\alpha^m-1)}, \notag 
\end{align}
and
\begin{align}
    \mu(E_n) \mu(E_m) &\geq \left(\frac{ 2\lfloor\alpha^m\rfloor  -1}{\alpha^m-1}\times r_m+\frac{d}{\alpha^m-1} \right) \left( \frac{2 \lfloor \alpha^n \rfloor-1}{\alpha^n-1} \times r_n \right) \notag \\
    &\geq \frac{(4\lfloor \alpha^m \rfloor-2)  r_n r_m}{\alpha^m-1}+\frac{2 d r_n}{\alpha^m-1}.
\end{align}
By considering upper/lower bounds for each
of $\mu(E_n \cap E_m)$ and $\mu(E_n)\mu(E_m)$, we obtain bounds for the (absolute) differences as follows.
\begin{align}
    \mu(E_n \cap E_m) -\mu(E_n)\mu(E_m) &\leq \frac{2(\lfloor \alpha^m \rfloor+1)r_n}{\alpha^n-1} \notag \\
    &\leq \frac{4\alpha^m  r_n}{\alpha^n-1},
\end{align}
where we have taken the upper bound for $\mu(E_n \cap E_m)$ and lower bound for $\mu(E_n)\mu(E_m)$.
Similarly, by considering opposite bounds, we obtain
\begin{align}
    \mu(E_n)\mu(E_m)-\mu(E_n \cap E_m) &\leq \frac{4 \alpha^m  r_n r_m}{(\alpha^n-1)(\alpha^m-1)}+\frac{2dr_n}{(\alpha^n-1)(  \alpha^m-1)}+ \frac{2(\lfloor \alpha^m\rfloor +1) r_n}{\alpha^n-1} \notag \\
        &\leq \frac{4 \alpha^{2m}r_n}{(\alpha^n-1)(  \alpha^m-1)}.
    \end{align}
Hence, overall we obtain
\begin{align*}
    |\mu(E_n)\mu(E_m)-\mu(E_n \cap E_m) | \leq \frac{4\alpha^m r_n}{(\alpha^n-1)(  \alpha^m-1)} + \frac{4 \alpha^m r_n}{\alpha^n-1} \\
    \leq \frac{4r_n}{\alpha^n-1} \times \frac{\alpha^m}{\alpha^m-1}   +   \frac{4c_2\alpha^m r_n}{\alpha^n} \\
    \leq  \frac{4r_n c_2}{\alpha^n} c_2+ \frac{4c_2r_n}{\alpha^{n-m}} \leq \frac{c_3r_n}{\alpha^{n-m}}.
\end{align*}

\end{proof}

\subsection{Proof of Theorem \ref{thm.recurrence.motivation} and Corollary \ref{return dimension corollary}}
\label{sec.proof.recurrence}

The proof follows step by step the proof of Theorem \ref{thm.BC.motivation}. The main step is to replace $E_n$ in place of $X_n^{-1}(A_n)$, and
and thus consider 
the indicator $\mathds{1}_{E_n}(\xi)=\mathds{1}_{B(\xi,r_n)}(\{\xi \alpha^n\})$. In particular we use Lemma \ref{nearly measure preserving for return} and Lemma \ref{return mixing} in place of Lemma \ref{Bn measure lemma} and Lemma \ref{near independence general case} respectively. 

\section{General sequences}\label{sec.general}
Our focus so far has been on the sequence $\{\xi\alpha^n\}$. A more general problem is to consider sequence representations $\{\xi f(n)\}$,
with $f:\mathbb{N}\to\mathbb{R}$ a function satisfying
$\limsup_{n\to\infty} f(n)=\infty$. Building upon Lemma \ref{near independence general case}, we have the following result:

\begin{lemma}\label{SBC_lemma2}
     We consider the sequence $X_n(\xi)=\{\xi f(n)\}$, with 
     $f(n)\to\infty$ monotone. Let $(r_n)_{n\in \mathbb{N}}$ be a sequence of real numbers taking values in $[0,1]$. For $(\zeta_n)_{n \in \mathbb{N}}\in[0,1]$, define
     the sequence of sets $(A_n)_{n\geq 0}$ via
          $A_n=[\zeta_n-r_n,\zeta_n+r_n]$. Then, there exists $c>0$ such that
    \begin{equation}
        |\mu(X^{-1}(A_n))-2r_n| \leq \frac{c r_n}{f(n)}, \label{limit close hit2}
        \end{equation}
for all $n\in\mathbb{N}$, and furthermore
        \begin{equation}
        |\mu(X^{-1}(A_n) \cap X^{-1}(A_m))-\mu(X^{-1}(A_n))\mu(X^{-1}(A_m))| \leq c r_n\frac{f(m)}{f(n)},\label{intersection H hit2}
    \end{equation}
    for all $m,n\in\mathbb{N}$ with $m<n$.
\end{lemma}
\begin{remark}
We remark that the proof follows step by step the proof of Lemma \ref{near independence general case}, where the specific case $f(n)=\alpha^n$ is considered.  
\end{remark}
\begin{remark}
The mixing condition in equation \eqref{intersection H hit2} should be contrasted with analogous mixing conditions arising in measure preserving dynamical systems. For the latter, the ratio term $f(m)/f(n)$ would normally be replaced by a rate term of the form $1/f(n-m)$. In the case $f(n)=\alpha^n$, then these two rate expressions match. 
\end{remark}
To obtain strong-Borel-Cantelli results for general sequences, we introduce the following decay condition on the function sequence $f(n)$.
\begin{definition}
    We say that the function sequence $f(n)$ satisfies {\bf rapid growth} if there exists $0\leq \beta<1$ such that
$$
\frac{1}{f(n)}\sum_{k=1}^{n}f(k)=O(n^{\beta}).\quad (\star)$$
\end{definition}
Sequences that satisfy the rapid growth equation $(\star)$
include exponential decaying sequences of the form
$f(n)=\alpha^n$, in which case we can take $\beta=0$.
The rapid growth equation $(\star)$ fails to hold for polynomial sequences of the form $f(n)=n^{\alpha}$ ($\alpha>0$). Certain super-polynomial cases, such as stretched exponential sequences can be shown to satisfy $(\star)$. We state the following result.

\begin{theorem}\label{thm.sbc.general}
Consider the process $X_n(\xi)=\{\xi f(n)\}$, where $f(n)$ is monotone increasing function, with $f(n)\to\infty$.
Suppose that
condition $(\star)$ is satisfied for some $\beta\in [0,1)$. Let $(r_n)_{n \in \mathbb{N}}$ be a sequence of real numbers with $r_n\to 0$ monotone and $\sum_n r_n=\infty$. For $\zeta\in[0,1]$ define
the sequence of sets $(A_n)_{n\geq 0}$ via
$A_n=[\zeta-r_n,\zeta+r_n]$.
If $r_n$ satisfies $r_n=O(n^{-\beta_{0}})$, with $\beta_{0}<1-\beta$ then 
\begin{equation}
    \lim_{n \rightarrow \infty} \frac{\sum_{k=1}^n\mathds{1}_{A_k}(\{\xi f(k)\})}{\sum_{k=1}^n 2r_k} =1,
\end{equation}
for Lebesgue almost every
$\xi\in[0,1]$.
\end{theorem}
\begin{remark}
For brevity, we have only stated the result concerning the strong Borel-Cantelli property. For these general sequences, it is not difficult to derive corresponding results on return time statistics, and eventually always hitting time statistics. 
\end{remark}

\begin{proof} To prove Theorem \ref{thm.sbc.general}, we
use Lemma \ref{SBC_lemma2} in conjunction with the later steps of proof of Lemma \ref{SBC lemma}.

Indeed, the main step from adapting the proof to Lemma
\ref{SBC lemma} is to estimate the right hand side of
equation \eqref{eq_bc_lemma_split1}. In the current setting, with $H_k= \mathds{1}_{A_k}(\{\xi f(k)\})$, this equation is bounded by 
\begin{align*}
    &\leq \sum_{m \leq s <t \leq n} cr_t 
    \frac{f(s)}{f(t)} +\sum_{m \leq k \leq n} \mu(H_k) \\
    &\leq \sum_{m <t \leq n} c r_t \sum_{s=m}^{t-1} \frac{f(s)}{f(t)} +\sum_{m \leq k \leq n} r_k\left(1+c\frac{f(m)}{f(n)}\right). \\
\end{align*}
Using condition $(\star)$, the right-hand inequality is therefore
$$O\left( \sum_{m \leq s <t \leq n} cr_t t^{\beta}\right).
$$
In analogy to the proof of Lemma \ref{SBC lemma}
we take $\Phi(n)=\sum_{1 \leq k \leq n} k^{\beta}r_k$,
and compare $\sum_{n}\mu(A_n)$ to the error term 
$\Phi(n)^{\frac{1}{2}+\epsilon}$, with $\epsilon>0$ arbitrary. In the case $r_k=\mathcal{O}(n^{-\beta_0})$, we must have
$$1-\beta_0>\frac{1}{2}(\beta-\beta_0+1+\epsilon).$$
Hence, we obtain $\beta_0<1-\beta$, and this completes the proof.
\end{proof}

\section*{AI statement}
No generative AI tools were used to generate mathematical results, proofs, or conjectures. An AI tool was used solely for LaTeX formatting assistance, in particular for the Tikz pictures and for minor editing suggestions after the first draft was written.

\section*{Appendix}
We list here the postponed proof of Lemma \ref{hausdorfcantellilemma}.
\begin{proof}[Proof of Lemma \ref{hausdorfcantellilemma}]
    For $(E_i)_{i \in \mathbb{N}}$ and $f$ as in the statement of the lemma we simply exhibit a suitable $\delta$-cover for the limsup and see that $H^f_{\delta}$ can be made arbitrarily small. To this end, fix $\epsilon>0$ and for $\delta>0$ we observe the following 2 facts:
    
    As $d(E_i) \rightarrow0$ we can find $N_1$ such that 
    \begin{align}\label{delta cover HC}
        d(E_i) \leq \frac{\delta}{2} ~ \text{for all} ~ i \geq N_1.
    \end{align}
    Furthermore, from the convergence property \eqref{convergencestatement HC} there is an $N_2$ such that
    \begin{align}\label{convergence HC}
        \sum_{i=N_2}^\infty f(d(E_i)) <\epsilon.
    \end{align}
    Let $N_3 = \max\{N_1,N_2\}$ . We see that the collection $(E_i)_{i \geq N_3}$ forms a $\delta$-cover using \eqref{delta cover HC} and the following observation
\begin{align*}
    \limsup_{i \rightarrow \infty} E_i=\bigcap_{j=1}^\infty \bigcup_{i=j}^\infty E_i \subseteq \bigcup_{i=N_3}^\infty E_i.
\end{align*}

Furthermore, from the $\eqref{convergence HC}$ we see that
\begin{align*}
    \mathcal{H}^f_\delta \left(  \limsup_{i \rightarrow \infty} E_i \right) \leq  \mathcal{H}^f_\delta \left( \bigcup_{i=N_3}^\infty E_i \right) \leq \sum_{i=N_3}^\infty f(d(E_i)) \leq \sum_{i=N_2}^\infty f(d(E_i))<\epsilon.
\end{align*}

\end{proof}

\bibliographystyle{alpha}
\bibliography{sample}

\end{document}